\documentclass[onefignum,onetabnum,onealgnum]{siamart251216}
\usepackage{amssymb,bm}
\usepackage{algpseudocode}
\usepackage{booktabs}
\usepackage{microtype}
\usepackage{placeins}
\allowdisplaybreaks
\numberwithin{equation}{section}
\newcommand{\M}{\mathcal M}
\newcommand{\dd}{\mathrm d}

\newcommand{\sgn}{\operatorname{sign}}

\newcommand{\norm}[1]{\left\|#1\right\|}

\newcommand{\Layer}[1]{%
  \makebox[0pt][l]{\includegraphics[page=#1]{fig2/labels4.pdf}}}

\newcommand{\PanelGrid}[2]{%
  \begingroup
  \setbox0=\hbox to 526bp{%
    \Layer{1}\Layer{2}\Layer{3}\Layer{4}% t = 1, 2, 3, 4
    \Layer{5}\Layer{6}\Layer{7}% epsilon = 10^{-3}, 10^{-10}, 0
    #1%
    \Layer{8}\Layer{#2}\hss}%
  \pdfxform0\relax
  \leavevmode\kern-.001bp\resizebox{\linewidth}{!}{\pdfrefxform\pdflastxform}\kern.001bp%
  \endgroup}

\newsiamremark{remark}{Remark}
\headers{CPEC for Surface Viscous Conservation Laws}{X. Li, L. Ling, and Y. Sun}
\title{Characteristic Prediction and Regularity-Guided Eulerian Correction for Viscous Conservation Laws on Surfaces
\thanks{
 Submitted to
\funding{This work was supported by the General Research
Fund (GRF 12300922, 12301824, 12301526) of the Hong Kong
Research Grants Council and the Guangdong and Hong Kong
Universities ``1+1+1'' Joint Research Collaboration Scheme
(project~2025A0505000014).}}}

\author{Xiaobin Li\thanks{Department of Mathematics, Hong Kong Baptist University, Hong Kong.}
\and Leevan Ling\footnotemark[1]
\and Yizhong Sun\footnotemark[1]}
\hypersetup{pdftitle={Characteristic Prediction and Regularity-Guided Eulerian Correction for Viscous Conservation Laws on Surfaces},pdfauthor={Xiaobin Li; Leevan Ling; Yizhong Sun}}
\begin{document}
\maketitle

\begin{abstract}
We present a characteristic predictor--Eulerian
corrector (CPEC) method for scalar viscous conservation laws
on surfaces, including the inviscid case.
The method builds on our operator-split characteristic
(OSC) formulation and addresses a difficulty that
persists even for positive viscosity: although the
solution may remain analytically smooth, its layers
can become too thin for the node set to resolve,
and strong-form numerical approximations may produce
spurious oscillations.
For a meshfree characteristic approximation based on RBF-FD, we
establish discrete vanishing-viscosity estimates and show
through a thin-layer consistency analysis why analytical
smoothness alone is insufficient to ensure reliable numerical
differentiation.
These considerations motivate a dual-time look-ahead strategy
based on Sobolev-scale native-norm profiles to estimate the regularity supported by scattered surface data.
The estimated regularity guides the adaptation of the kernel
smoothness order and identifies a small fraction of the surface where the original
conservation law is to be recomputed in an Eulerian framework by local DG or FV methods.
By analyzing the propagation of local errors,
we derive a patch-radius criterion that accounts
for both advection and diffusion.
The recomputed solutions are selectively accepted in the detected regions while retaining the characteristic approximation elsewhere, thereby confining mesh-based calculations and their advective CFL restriction to local subdomains.
Numerical experiments on closed and open surfaces illustrate the resolution of discontinuities and shocks without spurious oscillations across large, small, and zero viscosity, while restricting local mesh-based corrections to only a small fraction of the surface.
\end{abstract}


\section{Introduction}\label{sec:intro}
The transport of scalar quantities on curved surfaces arises
in various applications, including geophysical flows,
interfacial transport, and biological processes \cite{dziuk}.
Let $\mathcal M\subset\mathbb R^d$ be a smooth, compact,
orientable manifold of codimension one ($d=2,3$).
Denote by $\mathbf{\hat N}$ the unit normal vector field on
$\mathcal M$ and by
$\mathcal P:=I-\mathbf{\hat N}\mathbf{\hat N}^{T}$
the orthogonal projection onto the tangent space.
We consider the scalar viscous conservation law
\begin{equation}\label{eq:model}
\begin{cases}
\displaystyle
\frac{\partial u}{\partial t}
+\nabla_{\mathcal M}\boldsymbol\cdot\mathbf F(\mathbf x,u)
=\varepsilon\Delta_{\mathcal M}u
&\text{on }\mathcal M\times(0,T],\\
u(\cdot,0)=u_0
&\text{on }\mathcal M,
\end{cases}
\end{equation}
where $\varepsilon\geq0$ is the viscosity coefficient and
$\mathbf F(\mathbf x,v)$ is a smooth tangential flux for
each $v\in\mathbb R$.
Here,
$\nabla_{\mathcal M}:=\mathcal P\nabla$ and
$\Delta_{\mathcal M}:=\nabla_{\mathcal M}
\boldsymbol\cdot\nabla_{\mathcal M}$
denote the surface gradient and Laplace--Beltrami operator,
respectively, and
$\nabla_{\mathcal M}\boldsymbol\cdot\mathbf F$
denotes the surface divergence.
As in \cite{benartzi}, we assume that the flux is
geometry-compatible, i.e.,
$\nabla_{\mathcal M}^{\mathbf x}\boldsymbol\cdot
\mathbf F(\mathbf x,v)=0$ for every fixed $v\in\mathbb R$.
Appropriate boundary conditions are supplemented when
$\partial\mathcal M\neq\emptyset$.
For $\varepsilon=0$, weak solutions of \eqref{eq:model}
are in general not unique, and the entropy solution on a
closed manifold can be selected through the vanishing-viscosity
process \cite{kruzkov,benartzi}.
The vanishing-viscosity process thus provides a mathematical
link between viscous and hyperbolic conservation laws rather
than merely defining a limiting parameter regime.
This motivates the development of a unified numerical method
for \eqref{eq:model} over the entire range $\varepsilon\geq0$,
including the formation and propagation of discontinuities
in the inviscid case.

Existing numerical methods for surface transport problems
offer complementary advantages.
Mesh-based Eulerian methods, including surface finite element,
discontinuous Galerkin (DG), and finite volume (FV) methods
\cite{dziuk,dedner,giesselmann}, admit weak formulations and,
through appropriate numerical fluxes, a conservative treatment
of discontinuous solutions, but typically require a surface
triangulation and an advective CFL restriction when convection
is treated explicitly.
Embedding and meshfree methods offer geometric flexibility
through discretizations on embedding grids or scattered nodes
\cite{shankar2015,bayona2024}, while their strong-form
approximations often require stabilization in
convection-dominated problems
\cite{shankar2020,sokolov2019,tominec2023,bigoni2017}.
Characteristic methods, on the other hand, treat convection
through interpolation at departure points and, for prescribed
velocity fields, avoid the usual explicit advective CFL
restriction.
Their accuracy nevertheless depends on the regularity of
the transported data and the associated characteristic flow.
These complementary properties suggest retaining the
meshfree characteristic formulation wherever it remains
appropriate and resorting to conservative Eulerian
discretizations only where necessary.
The question is then how to identify such regions and
construct a suitable local correction without sacrificing
the advantages of the characteristic approximation elsewhere.

In \cite{trajectory}, we developed a TBRBF method for surface advection--diffusion equations by establishing the continuous equivalence between
the original surface PDE and an operator-split characteristic (OSC) system.
The numerical advantages of characteristic interpolation
for advection and RBF collocation for diffusion
were particularly evident in convection-dominated problems
with nonsmooth but continuous data.
The discontinuous rectangular wave in Shu's linear test,
for instance, was replaced by a continuous trapezoidal
profile in \cite{trajectory}, leaving the treatment of genuine
jumps and nonlinearly generated shocks largely unexplored.
For a given classical solution of \eqref{eq:model},
geometry compatibility allows the conservative equation to
be recast in the advection--diffusion form considered in
\cite{trajectory}, with the effective velocity
$\mathbf a(\mathbf x,u):=\partial_u\mathbf F(\mathbf x,u)$.
For sufficiently regular solutions, this reformulation
allows us to employ the local characteristic
representation underlying \cite{trajectory}.
Unlike the case of prescribed velocities, however,
the characteristic and evolution equations are coupled,
and the classical characteristic formulation may break
down upon shock formation.
Moreover, characteristic interpolation and pointwise
differentiation may introduce spurious oscillations
near discontinuities.
Since the regularity requirements are local in space
and time, the loss of regularity in one region does
not preclude the use of the characteristic formulation
elsewhere or at later times.
This motivates computing a global characteristic
prediction before identifying the regions where
the predicted solution requires correction.

The regularity requirements of the characteristic formulation
raise a further issue concerning the vanishing-viscosity
behavior of its numerical approximation.
Although positive viscosity may restore analytical smoothness,
the resulting solution can contain layers whose spatial scales
are too small to be resolved by the discrete node set.
To examine this issue, we discretize the OSC
formulation by polynomially augmented RBF-FD
and establish discrete vanishing-viscosity estimates
in Section~\ref{sec:global}.
The analysis shows that the discrete diffusion step approaches
the identity in the vanishing-viscosity limit at fixed
spatial resolution, so that diffusion alone cannot be relied
upon to suppress oscillations in the characteristic
interpolant.
Furthermore, the thin-layer consistency analysis in
Section~\ref{sec:reg} quantifies the dependence of the
differentiation error on the layer width and local stencil
configuration.
These results reveal the limitations of relying solely on
the analytical regularity of the solution in selecting a
numerical discretization.
What is needed instead is a local measure of the regularity
supported by the available discrete data.

The identification of nonsmooth regions on scattered nodes
has been addressed, for example, by the WENO generalized
finite difference method \cite{xia2025}
for hyperbolic conservation laws.
While their smoothness indicators are constructed from local
polynomial reconstructions in Euclidean domains, an extension
to curved surfaces requires an appropriate geometric
adaptation of these reconstructions.
In \cite{regularity}, we developed a local regularity
estimator based on Sobolev-scale native-norm profiles of
Whittle--Mat\'ern kernel interpolants.
The norm profiles can be evaluated directly from ambient
distances between scattered surface nodes, without local
parameterization, and provide an estimate of the Sobolev
order supported by the data rather than merely an indication
of relative smoothness.
This quantitative characterization is particularly relevant
to the present problem, as it relates the sampled data to
the regularity requirements of numerical differentiation.

\begin{figure}[t]
\centering
\includegraphics[width=.8\textwidth]{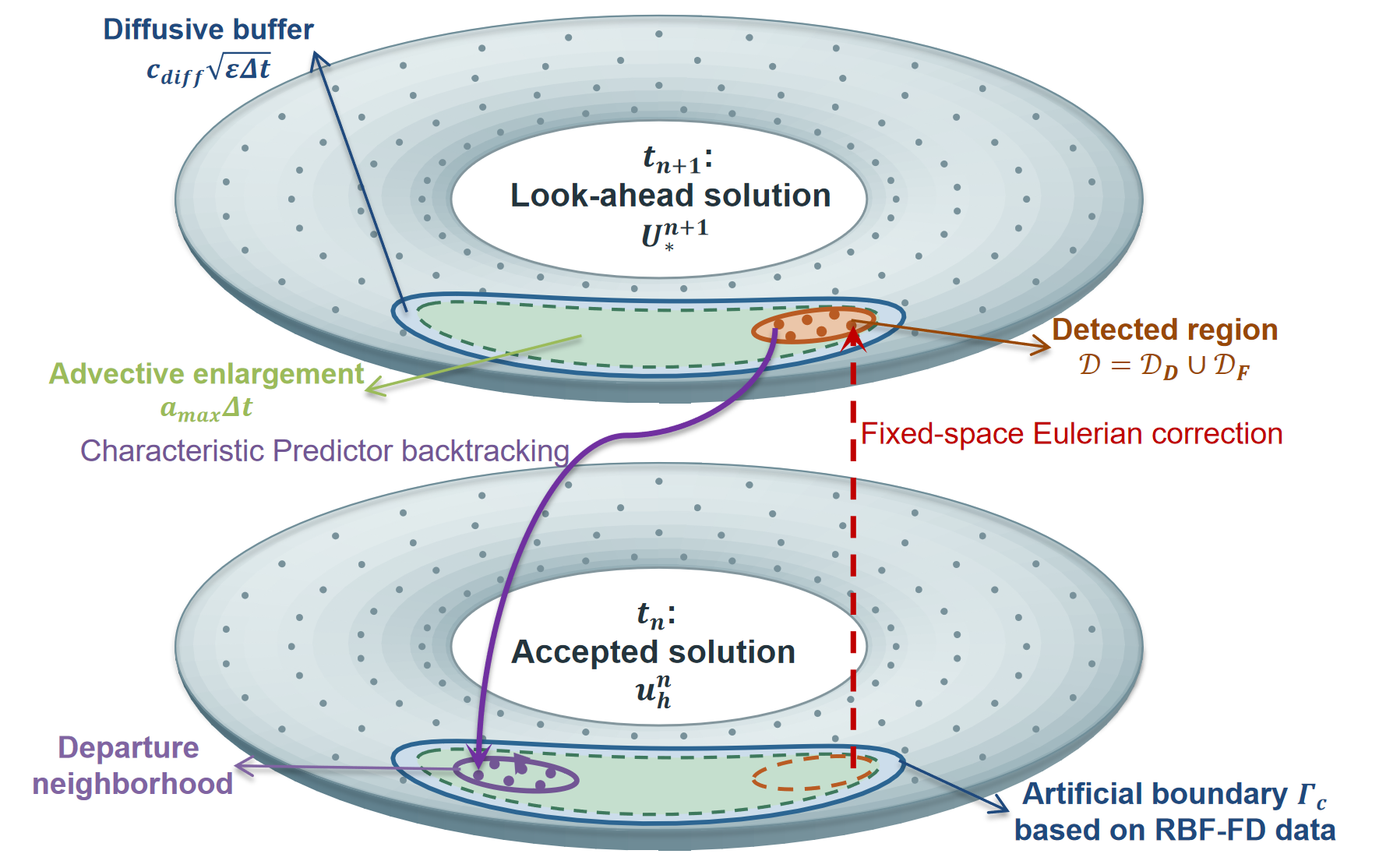}
\vspace{-1mm}
\caption{Schematic illustration of the CPEC method.
The characteristic look-ahead solution identifies
the detected region $\mathcal D$, which is enlarged
to a fixed computational region $\Omega_c$ to account
for advective propagation and diffusive spreading.
The original conservation law is recomputed over
$\Omega_c$ using RBF-FD boundary data at the two
time levels, and the resulting correction is accepted only within the detected region $\mathcal D$.}
\vspace{-1mm}
\label{fig:concept}
\end{figure}

We propose a regularity-guided CPEC method in which
the estimated regularity governs both the local kernel
smoothness order and the choice of PDE discretization.
In Section~\ref{sec:prediction}, we examine the discrete
vanishing-viscosity behavior and thin-layer resolution
of the characteristic RBF-FD approximation.
The regularity of the complete look-ahead solution
identifies regions requiring Eulerian recomputation,
while its variation along characteristic trajectories
guides local kernel adaptation.
Since the solution in a detected region may depend on
initial data outside that region, its local recomputation
requires an enlarged spatial domain.
In Section~\ref{sec:correction}, we derive a localized
error estimate to determine the corresponding advective
and diffusive enlargement.
As illustrated in Fig.~\ref{fig:concept}, the original
conservation law is recomputed on the enlarged regions
using RBF-FD boundary data, while the DG and FV
approximations are selectively retained according to
the regularity partition.
This procedure is related to a posteriori limiting
\cite{dumbser2014}, but involves a transition between
meshfree characteristic and mesh-based Eulerian
discretizations.
Numerical experiments in Section~\ref{sec:experiments}
investigate the method across different viscosity regimes.

\section{Look-ahead algorithm and data-driven regularity detection}\label{sec:prediction}
We first develop a local RBF-FD discretization of
the OSC formulation and examine its discrete
vanishing-viscosity behavior.
Together with the spatial resolution analysis,
this motivates a dual-time regularity strategy
for local kernel adaptation and Eulerian correction.

\subsection{Characteristic RBF-FD approximation and its vanishing-viscosity behavior}\label{sec:global}
For sufficiently regular solutions of \eqref{eq:model},
we consider the local OSC formulation underlying
\cite{trajectory},
\begin{equation}\label{eq:osc}
\begin{cases}
\displaystyle
\frac{\mathrm d\mathbf x}{\mathrm dt}
=\mathbf a(\mathbf x,u(\mathbf x,t)),\\[2mm]
\displaystyle
\frac{\mathrm d}{\mathrm dt}u(\mathbf x(t),t)
=\varepsilon\Delta_{\mathcal M}u(\mathbf x(t),t).
\end{cases}
\end{equation}
For a given classical solution, the geometry-compatibility
condition implies
\begin{align*}
\nabla_{\mathcal M}\boldsymbol\cdot\mathbf F(\mathbf x,u)
=\partial_v\mathbf F(\mathbf x,u)
\boldsymbol\cdot\nabla_{\mathcal M}u
=\mathbf a(\mathbf x,u)\boldsymbol\cdot\nabla_{\mathcal M}u.
\end{align*}
The system \eqref{eq:osc} thus follows from the
characteristic formulation in \cite{trajectory}.
Unlike the case of prescribed velocities, the two equations
in \eqref{eq:osc} are generally coupled through the
solution-dependent velocity.

The applicability of the characteristic formulation
in \cite{trajectory}
relies on the regularity of both the velocity field and
the solution.
While a velocity field that is uniformly locally
Lipschitz in space over the relevant time interval
permits the construction of characteristic trajectories, the
strong-form approximation of the second equation in
\eqref{eq:osc} requires the pointwise evaluation of
$\Delta_{\mathcal M}u$.
For the nonlinear problem considered here, the regularity
of the velocity field also depends on that of solution.
Let $q=d-1$ denote the intrinsic dimension of $\mathcal M$.
By the Sobolev embedding theorem \cite{adams},
\begin{align*}
H^s(\mathcal M)\hookrightarrow C^k(\mathcal M),
\qquad s>k+\frac q2,
\end{align*}
sufficient spatial regularity conditions for the induced
velocity to be locally Lipschitz and, for $\varepsilon>0$,
for the diffusion term to admit classical pointwise
evaluation are given by $s>1+q/2$ and $s>2+q/2$,
respectively.
These conditions may hold locally even when the solution
does not possess the corresponding regularity globally.

To accommodate such spatial variations of regularity,
we discretize the OSC system \eqref{eq:osc} by local,
polynomially augmented RBF-FD in place of the global
Kansa-type collocation 
used in \cite{trajectory}.
We denote the resulting predictor with kernel
smoothness order $m$ by $\mathrm{OSC\!-\!FD}_m$.
Compared with the method in \cite{trajectory},
$\mathrm{OSC\!-\!FD}_m$ constructs interpolation
and differentiation weights directly on local
surface stencils, discretizes diffusion by backward
Euler rather than Crank--Nicolson, and accommodates
solution-dependent characteristic velocities.
The local construction also allows the kernel order
and stencil size to vary with the regularity of
the sampled data.

Let $X=\{\mathbf x_i\}_{i=1}^N\subset\mathcal M$ be a
set of scattered nodes with fill distance
\begin{align*}
h_X:=\sup_{\mathbf x\in\mathcal M}
\min_{\mathbf x_j\in X}\|\mathbf x-\mathbf x_j\|_2.
\end{align*}
For a local stencil $X_i\subset X$ centered at
$\mathbf x_i$, the RBF-FD approximation of the
Laplace--Beltrami operator is given by
\begin{equation}\label{eq:fd}
\Delta_{\mathcal M}u(\mathbf x_i)
\approx
\sum_{\mathbf x_j\in X_i}w_{ij}u(\mathbf x_j)
=:\big[L_h(u|_X)\big]_i,
\end{equation}
where $u|_X=(u(\mathbf x_1),\ldots,u(\mathbf x_N))^T$.

As in \cite{trajectory,regularity}, we employ the globally
supported Whittle--Mat\'ern kernel
\begin{equation}\label{eq:matern-kernel}
\phi_{m,\alpha}(\mathbf x,\mathbf z)
=
\frac{2^{1-\nu}}{\Gamma(\nu)}r^\nu K_\nu(r),
\qquad
r=\alpha\|\mathbf x-\mathbf z\|_2,
\quad
\nu=m-\frac d2>0,
\end{equation}
where $\alpha>0$ is the scale parameter and $K_\nu$
denotes the modified Bessel function of the second kind.
The value at $r=0$ is defined by continuity.
For fixed $\alpha>0$, the native space of
$\phi_{m,\alpha}$ is norm-equivalent to
$H^m(\mathbb R^d)$ \cite[Theorem~10.47]{wendland}.
In constructing the differentiation weights in
\eqref{eq:fd}, we take $m>d/2+1$ so that the kernel
has continuous second derivatives.

For polynomial augmentation, we use the local tangential
coordinates
$\bm\xi_j=T_i^T(\mathbf x_j-\mathbf x_i)$ for any $\mathbf x_j\in X_i$,
where the columns of $T_i$ form an orthonormal basis
of the tangent space at $\mathbf x_i$.
On a sufficiently small neighborhood of $\mathbf x_i$,
let $\gamma_i$ be the local graph parametrization over
the tangent space, with $\gamma_i(0)=\mathbf x_i$.
The induced metric is the identity and its first
derivatives vanish at the origin, so that
$\Delta_{\mathcal M}u(\mathbf x_i)
=\Delta_{\bm\xi}(u\circ\gamma_i)(0)$.
Following \cite{flyer,shankar2015}, we determine the
differentiation weights by
\begin{equation}\label{eq:weights}
\begin{bmatrix}
K_i&Q_i\\
Q_i^T&0
\end{bmatrix}
\begin{bmatrix}
\mathbf w_i\\
\bm\lambda_i
\end{bmatrix}
=
\begin{bmatrix}
\big(
\Delta_{\mathcal M}
\phi_{m,\alpha}
(\mathbf x_i,\mathbf x_j)
\big)_j\\
\big(\Delta_{\bm\xi}P_k(0)\big)_k
\end{bmatrix},
\end{equation}
where the Laplace--Beltrami operator on the right-hand
side acts on the first argument of the kernel,
$[K_i]_{jk}=\phi_{m,\alpha}
(\mathbf x_j,\mathbf x_k)$, and
$[Q_i]_{jk}=P_k(\bm\xi_j)$.
Here, $\{P_k\}$ is a basis of $\mathbb P_p(\mathbb R^q)$
and the stencils are assumed to be polynomially
unisolvent.
We take $p\geq3$ to allow at least second-order
consistency of the differentiation formula for sufficiently
smooth solutions under appropriate weight bounds.
The polynomial constraints in \eqref{eq:weights} yield
\begin{equation}\label{eq:polynomial-exactness}
\sum_{\mathbf x_j\in X_i}w_{ij}P(\bm\xi_j)
=\Delta_{\bm\xi}P(0),
\qquad
P\in\mathbb P_p(\mathbb R^q).
\end{equation}
The corresponding interpolation weights are obtained
by replacing the differential functional in
\eqref{eq:weights} by point evaluation.

Let $t_n=n\Delta t$ and $u_h^n$ denote the accepted
numerical solution at $t_n$.
To advance the solution to $t_{n+1}$, we first solve
the characteristic ODE in \eqref{eq:osc} by backtracking
from each arrival node $\mathbf x_i$ to its departure
point $\mathbf y_i^n$.
Following the surface-restricted characteristic
integration in \cite{trajectory}, we employ the
first-order backtracking approximation
\begin{align*}
\mathbf y_i^n
=\operatorname{cp}\big(
\mathbf x_i-\Delta t\,
\mathbf a(\mathbf x_i,u_h^n(\mathbf x_i))
\big),
\end{align*}
where $\operatorname{cp}$ denotes the closest-point
mapping \cite{ruuth2008}.

Unlike the Crank--Nicolson discretization in
\cite{trajectory}, we employ a backward Euler discretization
of the second equation in \eqref{eq:osc} to avoid
evaluating second derivatives of potentially nonsmooth
data at the departure points.
Together with \eqref{eq:fd}, this gives the global
look-ahead update
\begin{equation}\label{eq:predictor}
(I-\varepsilon\Delta tL_h)U_*^{n+1}=F^n,
\qquad
F_i^n=u_h^n(\mathbf y_i^n),
\end{equation}
where the RBF interpolation and differentiation
formulas in the initial prediction are constructed
using a fixed reference kernel order $m_{\rm ref}$,
chosen from the kernel library introduced in
Section~\ref{sec:reg}. Moreover, the departure values are evaluated from the accepted
representation at $t_n$, using reference-kernel
interpolation in the RBF-FD regions and the local
DG or FV representation elsewhere. The resulting approximation $U_*^{n+1}$ is used to
assess the regularity of the solution after both
advection and diffusion before accepting or correcting
the numerical solution at $t_{n+1}$.

For $\varepsilon=0$, the update \eqref{eq:predictor}
reduces to characteristic interpolation.
It is therefore of interest to quantify the contribution
of the discrete diffusion step for small positive
viscosity.
Since this contribution depends on the differentiation
matrix $L_h$, we first examine the scaling of its
weights with respect to the spatial resolution.

By \eqref{eq:fd}, the infinity norm of the discrete
diffusion matrix is given by
$\norm{L_h}_\infty
=\max_{1\leq i\leq N}
\sum_{\mathbf x_j\in X_i}|w_{ij}|$.
Let
$R_i=\max_{\mathbf x_j\in X_i}\|\bm\xi_j\|_2$
denote the radius of the $i$th stencil in the local
tangential coordinates.
Taking $P(\bm\xi)=\|\bm\xi\|_2^2$ in
\eqref{eq:polynomial-exactness} gives
$2q=\Delta_{\bm\xi}P(0)
=\sum_{\mathbf x_j\in X_i}w_{ij}\|\bm\xi_j\|_2^2
\leq R_i^2\sum_{\mathbf x_j\in X_i}|w_{ij}|$.
For local stencils satisfying $R_i\leq c_Rh_X$ with
$c_R$ independent of $h_X$, we consequently have
$h_X^2\norm{L_h}_\infty\geq 2q/c_R^2$.
If, in addition, the scaled differentiation weights
satisfy
$\sum_{\mathbf x_j\in X_i}|w_{ij}|\leq C_wh_X^{-2}$
uniformly over $i$ and $h_X$, then
$h_X^2\norm{L_h}_\infty\asymp1$.
Such an upper bound depends on the uniform stability
of the local weight systems.
The following estimate retains the dependence on the
actual differentiation weights without imposing this
scaling.

\begin{proposition}[Discrete vanishing-viscosity estimate]
\label{prop:one}
Let $L_h$ be the discrete diffusion matrix in
\eqref{eq:predictor} and define
$D:=\frac{\varepsilon\Delta t}{h_X^2}$,
$C_h:=h_X^2\norm{L_h}_\infty$.
If $C_hD<1$, then the discrete diffusion resolvent
$S_h=(I-\varepsilon\Delta tL_h)^{-1}$ exists and satisfies
\begin{equation}\label{eq:resolvent}
\frac{C_hD}{1+C_hD}
\leq
\norm{S_h-I}_\infty
\leq
\frac{C_hD}{1-C_hD}.
\end{equation}
\end{proposition}

\begin{proof}
For any vector $V\in\mathbb R^N$, we have
\begin{align*}
\norm{(I-\varepsilon\Delta tL_h)V}_\infty
&\geq
\norm{V}_\infty
-\varepsilon\Delta t\norm{L_hV}_\infty\geq
(1-C_hD)\norm{V}_\infty.
\end{align*}
Since $C_hD<1$, the above inequality implies that
$(I-\varepsilon\Delta tL_h)V=0$ only if $V=0$.
Hence $I-\varepsilon\Delta tL_h$ is invertible.
Taking $V=S_hW$ for any $W\in\mathbb R^N$ in the
same inequality gives
$\norm{W}_\infty
\geq(1-C_hD)\norm{S_hW}_\infty$.
It follows that
\begin{align*}
\norm{S_h}_\infty
\leq{1}/(1-C_hD).
\end{align*}
The definition of $S_h$ gives
$S_h-I
=S_h-S_h(I-\varepsilon\Delta tL_h)=\varepsilon\Delta tS_hL_h$ to obtain
\begin{align*}
\norm{S_h-I}_\infty
&\leq
\varepsilon\Delta t
\norm{S_h}_\infty\norm{L_h}_\infty\leq\frac{C_hD}{1-C_hD},
\end{align*}
which gives the upper bound in \eqref{eq:resolvent}.
For the lower bound, we observe that
$(I-\varepsilon\Delta tL_h)(S_h-I)
=\varepsilon\Delta tL_h$.
Taking the matrix infinity norm on both sides yields
\begin{align*}
C_hD
&\leq
\norm{I-\varepsilon\Delta tL_h}_\infty
\norm{S_h-I}_\infty\leq
(1+C_hD)\norm{S_h-I}_\infty.
\end{align*}
The lower bound in \eqref{eq:resolvent} follows.
\end{proof}

When $C_h$ is bounded above and away from zero under
refinement, the two-sided estimate in \eqref{eq:resolvent}
gives $\norm{S_h-I}_\infty\asymp D$ for sufficiently small
$D$. Thus, the departure of the discrete diffusion
resolvent from the identity is precisely of order
$\varepsilon\Delta t/h_X^2$ in the operator norm.
For a prescribed tolerance $0<\eta<1$,
\eqref{eq:resolvent} further yields
\begin{equation}\label{eq:diffusion-tolerance}
D\leq\frac{\eta}{C_h(1+\eta)}
\quad\Longrightarrow\quad
\norm{S_h-I}_\infty\leq\eta
\quad\Longrightarrow\quad
D\leq\frac{\eta}{C_h(1-\eta)}.
\end{equation}
The two-sided estimate thus provides computable sufficient
and necessary conditions for the discrete diffusion step
to remain within a prescribed distance of the identity,
rather than a stability restriction on the implicit solve.

While \eqref{eq:diffusion-tolerance} characterizes the
discrete diffusion step in the operator norm, its actual
effect on the look-ahead solution also depends on the
transported data $F^n$.
For the particular look-ahead update in \eqref{eq:predictor},
we have
\begin{align*}
U_*^{n+1}-F^n
&=(S_h-I)F^n=\varepsilon\Delta tS_hL_hF^n.
\end{align*}
Consequently, for $C_hD<1$,
\begin{equation}\label{eq:datadiffusion}
\norm{U_*^{n+1}-F^n}_\infty
\leq
\frac{\varepsilon\Delta t}{1-C_hD}
\norm{L_hF^n}_\infty.
\end{equation}
The actual contribution of the diffusion step thus
depends on the discrete second derivatives of the
transported data.

While Proposition~\ref{prop:one} characterizes the
discrete vanishing-viscosity behavior of the predictor
\eqref{eq:predictor}, it does not ensure the accuracy
of characteristic interpolation.
Moreover, the RBF-FD weights need not satisfy the
sign conditions required for
$I-\varepsilon\Delta tL_h$ to be an M-matrix.
Consequently, the diffusion resolvent $S_h$ is not
guaranteed to be monotone or contractive in the
maximum norm.
As $C_hD$ decreases, diffusion produces only a small
perturbation of the transported data and therefore
cannot be relied upon to suppress interpolation-induced
oscillations.
We next examine the spatial resolution of such
structures.

\subsection{Spatial resolution and regularity-guided adaptation}\label{sec:reg}
The discrete vanishing-viscosity estimate in
Proposition~\ref{prop:one} characterizes the contribution
of diffusion to the characteristic approximation.
The accuracy of this approximation also depends on the
spatial scales of the underlying solution.
For example, the heat equation with step initial data
produces a smooth transition of width
$\mathcal O(\sqrt{\varepsilon t})$ \cite{evans}.
Similarly, the traveling-wave solution of the viscous
Burgers equation $u_t+uu_x=\varepsilon u_{xx}$ connecting
two constant states $u_L>u_R$ is given by \cite{leveque}
\begin{align*}
u(x,t)=c-\frac{u_L-u_R}{2}
\tanh\left(\frac{(u_L-u_R)(x-ct)}{4\varepsilon}\right),
\qquad c=\frac{u_L+u_R}{2}.
\end{align*}
Its transition scale is of order
$\varepsilon/(u_L-u_R)$.
In both cases, the transition may become narrower than
the spatial resolution of the node set as the viscosity
decreases, despite the smoothness of the solution.

To examine the corresponding scale introduced by the
backward Euler discretization of the OSC system
\eqref{eq:osc}, consider its spatially continuous form
$V-\varepsilon\Delta t\Delta_{\mathcal M}V=f$,
where $f$ denotes the transported data.
For the one-dimensional model on $\mathbb R$ with
$f=\mathbf 1_{\{x>0\}}$ and $\varepsilon>0$, matching
$V$ and $V'$ at the origin gives the bounded solution
\begin{align*}
V(x)=
\begin{cases}
\frac12\exp(x/\sqrt{\varepsilon\Delta t}),
& x<0,\\[1mm]
1-\frac12\exp(-x/\sqrt{\varepsilon\Delta t}),
& x\geq0.
\end{cases}
\end{align*}
The distance between the levels $V=0.1$ and $V=0.9$
is therefore
\begin{equation}\label{eq:layerwidth}
\ell_{\rm BE}=2\log(5)\sqrt{\varepsilon\Delta t},
\qquad
\frac{\ell_{\rm BE}}{h_X}=2\log(5)\sqrt D.
\end{equation}
Thus, the small-$D$ regime in Proposition~\ref{prop:one}
also corresponds to a poorly resolved transition in
this particular model.

For smooth transition profiles such as the heat and
Burgers profiles above, we examine how their spatial
scales enter the consistency estimate of the RBF-FD
differentiation formula \eqref{eq:fd}.
Let $v=u\circ\gamma_i$ in the local tangential coordinates
introduced in Section~\ref{sec:global}.
By the polynomial exactness condition
\eqref{eq:polynomial-exactness}, the Taylor polynomial
of $v$ of degree $p$ at the origin is differentiated
exactly.
For $v\in C^{p+1}$ on a neighborhood containing the
segments joining the origin to the stencil points,
the standard Taylor remainder estimate for numerical
differentiation \cite{davydov} gives
\begin{equation}\label{eq:weightmoment}
\begin{aligned}
\left|\big[L_h(u|_X)\big]_i
-\Delta_{\mathcal M}u(\mathbf x_i)\right|
&\leq\frac{|v|_{p+1,\infty}}{(p+1)!}W_{i,p}, \quad \mathrm{with ~ }W_{i,p}
:=\sum_{\mathbf x_j\in X_i}
|w_{ij}|\|\bm\xi_j\|_2^{p+1},
\end{aligned}
\end{equation}
where $|v|_{p+1,\infty}$ denotes the supremum of the
absolute values of the $(p+1)$st directional derivatives
in unit directions over these segments.

Using the stencil radius $R_i$, we have
\begin{align*}
W_{i,p}
\leq
\left(R_i^2\sum_{\mathbf x_j\in X_i}|w_{ij}|\right)
R_i^{p-1}
\leq Ch_X^{p-1},
\end{align*}
where the last inequality follows from the stencil
radius and uniform weight bounds in
Section~\ref{sec:global}.
For smooth transition profiles of amplitude $A\neq0$
and length scale $\ell>0$ satisfying
$|v|_{p+1,\infty}\leq C|A|\ell^{-p-1}$,
the estimate \eqref{eq:weightmoment} yields
\begin{equation}\label{eq:layererror}
\begin{aligned}
\left|\big[L_h(u|_X)\big]_i
-\Delta_{\mathcal M}u(\mathbf x_i)\right|
\leq C\frac{|A|}{\ell^{p+1}}W_{i,p}\leq C\frac{|A|}{\ell^2}
\left(\frac{h_X}{\ell}\right)^{p-1},
\end{aligned}
\end{equation}
where $C$ is independent of $A$, $\ell$ and $h_X$.
Relative to the second-derivative scale $|A|/\ell^2$,
the error bound loses its small parameter when
the layer becomes under-resolved.
In the backward Euler update \eqref{eq:predictor},
multiplying \eqref{eq:layererror} by
$\varepsilon\Delta t$ gives a diffusion consistency
residual bound with the factor
$\varepsilon\Delta t/\ell^2$.
For smooth layers with
$\ell\asymp\sqrt{\varepsilon\Delta t}$,
this factor is of order one.
Implicit time discretization therefore does not
remove the need to resolve such layers spatially.

The weighted moment $W_{i,p}$ also provides a
practical criterion for stencil selection, accounting
for both the scaled weight magnitude and the stencil
radius relative to the layer width.
Increasing the stencil size may improve the local
weight system, but also enlarges the approximation
region without improving the sampling resolution.
For fixed polynomial degree and kernel parameters,
we select the stencil with the smallest $W_{i,p}$
among candidates satisfying the polynomial
unisolvency and weight requirements.
This reduces the stencil-dependent factor in
\eqref{eq:weightmoment} over a common smooth
neighborhood.

Since the local layer widths and higher derivatives
in \eqref{eq:layererror} are generally unknown, we
seek a data-driven criterion for selecting the
local discretization.

For a neighborhood of $\mathbf z\in\mathcal M$ with
local samples $(X_z,Y)$, we employ the Sobolev-scale
norm profile introduced in \cite{regularity}.
For nonconstant data, the data vector $Y$ is normalized
to unit discrete $\ell_h^2$ norm, and the kernel
interpolants $u_m$ satisfying $u_m|_{X_z}=Y$ give
the profile
\begin{equation}\label{eq:profile}
\eta_z(m)=\norm{u_m}_{\mathcal N_{\Phi_m}}
=\left(Y^T\Phi_m(X_z,X_z)^{-1}Y\right)^{1/2},
\end{equation}
where $\Phi_m=2^{\nu-1}\Gamma(\nu)\phi_{m,\alpha}$
is the Mat\'ern kernel in \eqref{eq:matern-kernel}
with the normalization used in \cite{regularity}.
As a smooth transition approaches a discontinuous
profile, its samples on a fixed stencil containing
no nodes on the limiting interface converge to
those of the discontinuous profile.
By continuity of the quadratic form in
\eqref{eq:profile}, the corresponding native-norm
values converge at each tested kernel order,
provided that the limiting data vector is nonzero
before normalization.
Thus, an analytically smooth but under-resolved
layer may exhibit a norm profile similar to that
of discontinuous data.
By the native-space equivalence of the restricted kernel
with $H^{m-1/2}(\mathcal M)$ \cite{fuselier2012},
we define the calibrated intrinsic regularity estimate
\begin{equation}\label{eq:intrinsic-regularity}
s(z)=\widetilde m(z)-\tfrac12,
\qquad \mathrm{with} ~
\widetilde m(z)=
\arg\max_{m\in[m_{\min},m_{\max}]}
\frac{|(\log\eta_z(m))''|}
{\big(1+((\log\eta_z(m))')^2\big)^{3/2}},
\end{equation}
where the maximum-curvature criterion is used when a
distinct elbow is present and the endpoint conventions
of \cite{regularity} are adopted otherwise.
Constant data are assigned to the smooth class.
We employ the secant screening and, where appropriate,
the stencil-shift refinement of \cite{regularity}
to reduce the computational cost and improve localization.
Any shifted differentiation stencil is required to
satisfy the local support and weight requirements.

To guide the local discretization, recall that the
Sobolev embedding conditions in Section~\ref{sec:global}
provide sufficient regularity requirements for classical
pointwise differentiation.
For the interface-type singularities considered here,
a more structure-specific classification is obtained
from the critical Sobolev indices $1/2$, $3/2$, and $5/2$
associated with jumps in the function, its first derivative,
and its second derivative, respectively \cite{regularity}.
These indices are independent of the intrinsic dimension
for piecewise-smooth profiles across smooth codimension-one
interfaces.
In particular, imposing the general embedding condition
$s>2+q/2$ may exclude regular interface-type profiles
that still admit classical second derivatives.
We therefore adopt $s_D=3/2$ and $s_R=5/2$ as
feature-based thresholds for the selection of local
discretizations.

At each time step, we apply the regularity estimator
\eqref{eq:intrinsic-regularity} to the look-ahead solution
$U_*^{n+1}$ for both transport and diffusion
over the current time interval.
Denoting the resulting regularity estimate near
$\mathbf x_i$ by $s_i^*$, we partition the node set into
\begin{equation}\label{eq:partition}
\begin{cases}
\displaystyle X_R=\{\mathbf x_i\in X:s_i^*>s_R\},\\
\displaystyle X_D=\{\mathbf x_i\in X:s_D<s_i^*\leq s_R\},\\
\displaystyle X_F=\{\mathbf x_i\in X:s_i^*\leq s_D\}.
\end{cases}
\end{equation}
The tested range of kernel orders is chosen to cover
both thresholds, with lower-end saturated estimates
assigned to $X_F$.
The corresponding dual-time decision rule is summarized
in Table~\ref{tab:dual-time}.
The Eulerian discretizations associated with $X_D$
and $X_F$ are developed in Section~\ref{sec:correction}.

\begin{table}[t]
\centering
\caption{Dual-time regularity-guided discretization with threshold
$s_D=3/2$ and $s_R=5/2$. Here,  $s_i^*$ is the resulting regularity estimate of the look-ahead solution
$U_*^{n+1}(\mathbf x_i)$, $s_i^{\rm dep}$ denote the regularity estimate of
the accepted solution $u_h^n$ near the departure point
$\mathbf y_i^n$,  and $\delta_s>0$ is a prescribed tolerance for changes
in the estimated regularity. The Eulerian correction schemes are described in
Section~\ref{sec:solvers}.}
\label{tab:dual-time}
\small
\begin{tabular}{@{}ccl@{}}
\toprule
Regularity criterion & Local discretization & Treatment\\
\midrule
$s_i^*>s_R$
&
$\mathrm{OSC\!-\!FD}_m$
&
\shortstack[l]{
Kernel adaptation  
if $|s_i^{\rm dep}-s_i^*|>\delta_s$
}
\\[2mm]
$s_D<s_i^*\leq s_R$
&
$\mathrm{LEC\!-\!DG}_1$
&
Eulerian correction
\\[1mm]
$s_i^*\leq s_D$
&
$\mathrm{LEC\!-\!FV}_0$
&
Eulerian correction
\\
\bottomrule
\end{tabular}
\end{table}

Within $X_R$, the regularity may change substantially
along a characteristic trajectory without crossing the
threshold $s_R$.
Since the attainable approximation order is limited by
the target regularity \cite{fuselier2012}, we adopt a
dual-time strategy to adjust the local kernel smoothness
order.
Let $s_i^{\rm dep}$ be obtained by applying the
regularity estimator \eqref{eq:intrinsic-regularity}
to the accepted nodal data at $t_n$ on a stencil
centered near the departure point $\mathbf y_i^n$.
For $\mathbf x_i\in X_R$, we adjust the kernel order if
\begin{equation}\label{eq:regularity-change}
|s_i^{\rm dep}-s_i^*|>\delta_s,
\end{equation}
where $\delta_s>0$ is a prescribed tolerance for changes
in the estimated regularity.
Let $\mathcal L\subset(d/2+1,\infty)$ be a finite library
of available kernel orders with reference order
$m_{\rm ref}=\max\mathcal L$.
$m_{\rm ref}$ is used in the
initial look-ahead prediction at every time step,
whereas kernel adaptation is restricted to the
current characteristic recomputation.
For nodes satisfying \eqref{eq:regularity-change},
we select the admissible order in $\mathcal L$ nearest to
\begin{equation}\label{eq:target}
m_i^{\rm tar}=s_i^*+\tfrac12+\delta_0,
\qquad \delta_0>0.
\end{equation}
The target order is chosen slightly above the
estimated ambient regularity.
The selected order is subject to the local stencil and
weight requirements.
Ambiguous regularity comparisons arising from secant
screening are refined using the corresponding norm
profiles.

Among the nodes in $X_R$ satisfying
\eqref{eq:regularity-change}, those with adjusted
kernel orders are grouped into connected components
according to their differentiation-stencil connectivity.
Each component defines a local recomputation region
$\Omega_A$.
The differentiation weights and, where RBF
interpolation is used, the departure interpolation
weights are updated, while the characteristic
departure points remain unchanged.
Denote the resulting transported data by $f_R^n$, and denote $u_*^{n+1}$ the local RBF reconstruction
of the initial look-ahead solution $U_*^{n+1}$.
For $\varepsilon>0$, the local characteristic problem
takes the form
\begin{equation}\label{eq:adapted}
\begin{cases}
u_R^{n+1}-\varepsilon\Delta t\Delta_{\mathcal M}u_R^{n+1}
=f_R^n
&\text{in }\Omega_A,\\
u_R^{n+1}=u_*^{n+1}
&\text{on }\partial\Omega_A.
\end{cases}
\end{equation}
In the RBF-FD discretization of \eqref{eq:adapted},
only the nodal values associated with the current
component are recomputed, using the adjusted kernel
orders.
Values at all other stencil nodes are fixed to those
of the initial look-ahead solution $U_*^{n+1}$.
For $\varepsilon=0$, only the characteristic
interpolation is recomputed.
The local characteristic recomputation is performed
on the selected regions in $X_R$, independently of
the Eulerian corrections on the regions identified
by $X_D\cup X_F$ in Section~\ref{sec:correction}.
The resulting characteristic approximation is denoted
by $u_R^{n+1}$, with the initial look-ahead values
retained wherever no kernel adaptation is performed.

\section{Local Eulerian correction}\label{sec:correction}
The regularity-guided strategy in Section~\ref{sec:reg}
identifies regions where the characteristic RBF-FD
approximation needs to be replaced.
To recover the solution in these regions using the
original conservation law, the local computational
domains should account for the propagation of the
initial data and admit sufficiently accurate artificial
boundary data.
We therefore examine the spatial dependence of the
correction through a localized $L^1$ estimate.
Conservative DG and FV formulations are then employed
to accommodate the reduced regularity within the
resulting subdomains.
To retain the time-stepping advantage of the
characteristic method and its approximation accuracy
in regular regions, we perform local time stepping
and accept the recomputed solutions only in the
detected regions.

\subsection{Local correction PDEs and patch construction}\label{sec:patch}
Let $\mathcal T_h$ be a shape-regular auxiliary mesh
of a piecewise flat approximation $\mathcal M_h$
of $\mathcal M$, consisting of straight segments
for curves and planar triangles for surfaces.
We assume a piecewise smooth bijective lift
$\pi:\mathcal M_h\to\mathcal M$.
According to the regularity partition \eqref{eq:partition},
we assign each lifted cell containing nodes in $X_F$
to the FV class, and each remaining cell containing
nodes in $X_D$ to the DG class.
Let $\mathcal D_D$ and $\mathcal D_F$ denote the
corresponding cell unions within a connected detected
region $\mathcal D=\mathcal D_D\cup\mathcal D_F$.
The solution in $\mathcal D$ may depend on initial
data outside this region at $t_n$.
Moreover, placing the artificial boundary directly
at the interface between the marked and unmarked
regions may require boundary values reconstructed
from data of insufficient regularity.
We therefore enlarge $\mathcal D$ to a computational
region $\Omega_c\supseteq\mathcal D$ to include the
relevant initial data and place the artificial
boundary in regions where the RBF-FD approximation
is retained.

Before introducing the numerical discretizations,
we consider the continuous local correction problem
over $\Omega_c$.
Let $w$ denote the solution of the original
conservation law restricted to this region with
approximate initial and boundary data,
\begin{equation}\label{eq:correction}
\begin{cases}
w_t+\nabla_{\mathcal M}\boldsymbol\cdot\mathbf F(\mathbf x,w)
=\varepsilon\Delta_{\mathcal M}w
&\text{in }\Omega_c\times(t_n,t_{n+1}], \quad\varepsilon>0,\\
w(\cdot,t_n)=u_h^n|_{\Omega_c}
&\text{in }\Omega_c,\\
w=g_h
&\text{on }\Gamma_c\times(t_n,t_{n+1}],
\end{cases}
\end{equation}
where $\Gamma_c=\partial\Omega_c\setminus\partial\mathcal M$
is the artificial boundary and $g_h$ is reconstructed
from the surrounding regular RBF-FD look-ahead solutions.
For $\varepsilon=0$, the exterior data are used through
an entropy-admissible boundary treatment.

With exact initial and admissible boundary data,
the solution of \eqref{eq:correction} coincides with
the restriction of the global solution to $\Omega_c$,
provided that the local problem is well posed.
To determine the extent of $\Omega_c$, we examine
the localization error between these two continuous
PDE solutions prior to the DG or FV discretization.
Setting $e=w-u$ and
$\mathbf G=\mathbf F(\mathbf x,w)-\mathbf F(\mathbf x,u)$,
we obtain the error equation
\begin{align*}
e_t+\nabla_{\mathcal M}\boldsymbol\cdot\mathbf G
=\varepsilon\Delta_{\mathcal M}e.
\end{align*}
Let $a_{\max}$ be an upper bound of
$|\partial_v\mathbf F(\mathbf x,v)|$ over $\mathcal M$
and an interval containing the values of both solutions.
By the fundamental theorem of calculus,
\begin{align*}
\mathbf G
&=\int_u^w\partial_v\mathbf F(\mathbf x,v)\,\dd v=e\int_0^1
\partial_v\mathbf F(\mathbf x,u+\lambda e)\,\dd\lambda,
\end{align*}
which yields $|\mathbf G|\leq a_{\max}|e|$.
Defining $E=|e|$ and $\mathbf Q=\sgn(e)\mathbf G$,
we have $|\mathbf Q|\leq a_{\max}E$.

For $\varepsilon=0$, the entropy comparison principle
\cite{kruzkov,benartzi} gives the local Kato inequality
$E_t+\nabla_{\mathcal M}\boldsymbol\cdot\mathbf Q\leq0$.
For $\varepsilon>0$ and sufficiently regular viscous
solutions, consider the smooth approximation
$\eta_\delta(e)=(e^2+\delta^2)^{1/2}$ of $|e|$.
Multiplying the error equation by $\eta_\delta'(e)$
and using
$\nabla_{\mathcal M}\eta_\delta'(e)
=\eta_\delta''(e)\nabla_{\mathcal M}e$
in the product rules for the divergence and
Laplace--Beltrami operators, we obtain
\begin{align*}
\partial_t\eta_\delta(e)
+\nabla_{\mathcal M}\boldsymbol\cdot
\big(\eta_\delta'(e)\mathbf G\big)
-\varepsilon\Delta_{\mathcal M}\eta_\delta(e)
&=\eta_\delta''(e)
\big(\mathbf G\boldsymbol\cdot\nabla_{\mathcal M}e
-\varepsilon|\nabla_{\mathcal M}e|^2\big)\leq\frac{a_{\max}^2\delta}{4\varepsilon},
\end{align*}
where the last inequality follows from
$|\mathbf G|\leq a_{\max}|e|$, Young's inequality,
and $\eta_\delta''(e)e^2\leq\delta$.
Letting $\delta\to0^+$ gives the Kato inequality
\begin{equation}\label{eq:kato}
E_t+\nabla_{\mathcal M}\boldsymbol\cdot\mathbf Q
\leq\varepsilon\Delta_{\mathcal M}E.
\end{equation}
The above derivation applies to sufficiently regular
viscous solutions, and we subsequently use
\eqref{eq:kato} in its distributional form
\cite{endal}.

To examine the propagation of the error towards
$\mathcal D$ at $t_{n+1}$, we consider the surface
neighborhoods
$B_r(\mathbf z)=\{\mathbf x\in\mathcal M:
b(\mathbf x)<r\}$, with
$b(\mathbf x)=|\mathbf x-\mathbf z|$,
where $\mathbf z\in\mathcal M$ and $r>0$ are chosen
such that $\mathcal D\subset B_r(\mathbf z)$.
To construct a spatial cutoff function for the
Kato inequality \eqref{eq:kato}, we first derive
bounds on the surface derivatives of $b$.
For $\mathbf x\neq\mathbf z$, the tangential projector
gives $\nabla_{\mathcal M}b
=\mathcal P(\mathbf x-\mathbf z)/b$,
and hence $|\nabla_{\mathcal M}b|\leq1$.
Moreover, applying the product rule to
$b^2=\sum_{k=1}^d(x_k-z_k)^2$ gives
\begin{align*}
2b\Delta_{\mathcal M}b
+2|\nabla_{\mathcal M}b|^2
&=2\sum_{k=1}^d|\nabla_{\mathcal M}x_k|^2
+2(\mathbf x-\mathbf z)\boldsymbol\cdot\Delta_{\mathcal M}\mathbf x=2q+2(\mathbf x-\mathbf z)
\boldsymbol\cdot\Delta_{\mathcal M}\mathbf x,
\end{align*}
where we used
$\sum_{k=1}^d|\nabla_{\mathcal M}x_k|^2
=\operatorname{tr}(\mathcal P^T\mathcal P)=q$.
Consequently, since $q\geq1$,
\begin{align*}
\Delta_{\mathcal M}b
=\frac{q-|\nabla_{\mathcal M}b|^2}{b}
+\frac{\mathbf x-\mathbf z}{b}
\boldsymbol\cdot\Delta_{\mathcal M}\mathbf x
\geq-\kappa_{\mathcal M},
\end{align*}
where $\kappa_{\mathcal M}
=\sup_{\mathbf x\in\mathcal M}
|\Delta_{\mathcal M}\mathbf x|$.
We thus have
\begin{equation}\label{eq:distance-bound}
|\nabla_{\mathcal M}b|\leq1,\qquad
\Delta_{\mathcal M}b\geq-\kappa_{\mathcal M}
\quad\text{for }\mathbf x\neq\mathbf z.
\end{equation}

Starting from $B_r(\mathbf z)$ at $t_{n+1}$,
we define the backward advective radius
$R(t)=r+a_{\max}(t_{n+1}-t)$
to account for the propagation of the initial data.
To further accommodate the influence of diffusion,
we introduce a buffer of width $\rho>0$,
forming the annulus
$A_\rho(t)=\{\mathbf x\in\mathcal M:
R(t)<b(\mathbf x)<R(t)+\rho\}$.
The following proposition quantifies the correction
error in terms of the initial-data error over the
enlarged neighborhood and the error within the
surrounding annulus.

\begin{proposition}[Localization estimate]
\label{prop:patch}
Let $u$ be a bounded solution of \eqref{eq:model}
and $w$ a bounded solution of the continuous local
problem \eqref{eq:correction} over
$\Omega_c\times[t_n,t_{n+1}]$.
Assume local $L^1$ continuity in time and that
the Kato inequality \eqref{eq:kato} holds for
$e=w-u$ on this space-time region.
For any buffer width $\rho>0$ such that
$\overline{B_{R(t_n)+\rho}(\mathbf z)}
\Subset\Omega_c\setminus\partial\mathcal M$,
we have
\begin{equation}\label{eq:patchbound}
\begin{aligned}
\norm{e(t_{n+1})}_{L^1(B_r)}
&\leq\norm{e(t_n)}_{L^1(B_{R(t_n)+\rho})}+
\frac{\varepsilon(6+2\kappa_{\mathcal M}\rho)}{\rho^2}
\int_{t_n}^{t_{n+1}}
\norm{e(t)}_{L^1(A_\rho(t))}\,\dd t.
\end{aligned}
\end{equation}
\end{proposition}

\begin{proof}
Let $\chi\in C^2(\mathbb R)$ be the nonincreasing
cutoff function
\begin{align*}
\chi(s)=
\begin{cases}
1,&s\leq0,\\
1-10s^3+15s^4-6s^5,&0<s<1,\\
0,&s\geq1,
\end{cases}
\end{align*}
satisfying $\norm{\chi'}_\infty\leq2$ and
$\norm{\chi''}_\infty\leq6$.
We define
$\varphi(\mathbf x,t)=
\chi((b(\mathbf x)-R(t))/\rho)$,
which equals one on $B_{R(t)}$ and is compactly
supported in $\Omega_c$.
Multiplying \eqref{eq:kato} by $\varphi$ and
integrating over $\Omega_c\times(t_n,t_{n+1})$,
integration by parts in space and time gives
\begin{align*}
\left[\int_{\Omega_c}E\varphi\,\dd S
\right]_{t_n}^{t_{n+1}}
&\leq
\int_{t_n}^{t_{n+1}}\int_{\Omega_c}
\big(E\varphi_t+
\mathbf Q\boldsymbol\cdot\nabla_{\mathcal M}\varphi+
\varepsilon E\Delta_{\mathcal M}\varphi\big)
\,\dd S\,\dd t\\
&\leq
\int_{t_n}^{t_{n+1}}\int_{\Omega_c}
E\big(\varphi_t+a_{\max}|\nabla_{\mathcal M}\varphi|
+\varepsilon\Delta_{\mathcal M}\varphi\big)
\,\dd S\,\dd t,
\end{align*}
where the spatial boundary terms vanish by the support
of $\varphi$ and the last inequality follows from
$|\mathbf Q|\leq a_{\max}E$.
For distributional solutions, the same inequality
follows using temporal cutoffs and the assumed
$L^1$ time continuity.
Since $R'(t)=-a_{\max}$, the chain rule and the
distance estimates \eqref{eq:distance-bound} give
\begin{align*}
\varphi_t+a_{\max}|\nabla_{\mathcal M}\varphi|
&=\frac{a_{\max}\chi'}{\rho}
(1-|\nabla_{\mathcal M}b|)\leq0,\\
\Delta_{\mathcal M}\varphi
&=\frac{\chi''}{\rho^2}|\nabla_{\mathcal M}b|^2
+\frac{\chi'}{\rho}\Delta_{\mathcal M}b\leq\frac{6+2\kappa_{\mathcal M}\rho}{\rho^2}.
\end{align*}
Noting that the derivatives of $\varphi$ vanish
outside $A_\rho(t)$, we obtain
\begin{align*}
\left[\int_{\Omega_c}E\varphi\,\dd S
\right]_{t_n}^{t_{n+1}}
\leq
\frac{\varepsilon(6+2\kappa_{\mathcal M}\rho)}{\rho^2}
\int_{t_n}^{t_{n+1}}
\norm{e(t)}_{L^1(A_\rho(t))}\,\dd t.
\end{align*}
The desired estimate follows from
$\varphi(\cdot,t_{n+1})=1$ on $B_r$ and
$0\leq\varphi(\cdot,t_n)
\leq\mathbf 1_{B_{R(t_n)+\rho}}$.
\end{proof}

The initial-data term in the localized error estimate
\eqref{eq:patchbound} suggests enlarging $B_r$ by the
advective propagation distance $a_{\max}\Delta t$
and the diffusive buffer width $\rho$.
For $\varepsilon=0$, no diffusive buffer is required.
For $\varepsilon>0$, the annular contribution in
\eqref{eq:patchbound} satisfies
\begin{align*}
\frac{\varepsilon(6+2\kappa_{\mathcal M}\rho)}{\rho^2}
\int_{t_n}^{t_{n+1}}
\norm{e(t)}_{L^1(A_\rho(t))}\,\dd t
\leq
\frac{\varepsilon\Delta t}{\rho^2}
(6+2\kappa_{\mathcal M}\rho)
\sup_{t_n\leq t\leq t_{n+1}}
\norm{e(t)}_{L^1(A_\rho(t))}.
\end{align*}
For local buffers with bounded $\kappa_{\mathcal M}\rho$,
the multiplier of the annular error is bounded by
$C\varepsilon\Delta t/\rho^2$.
We therefore choose
$\rho=c_{\rm diff}\sqrt{\varepsilon\Delta t}$
to keep this multiplier bounded as
$\varepsilon\Delta t$ varies.
Together with the advective increment, this gives
the patch-radius rule
\begin{equation}\label{eq:radius}
R_{\rm patch}
=r+a_{\max}\Delta t
+c_{\rm diff}\sqrt{\varepsilon\Delta t}.
\end{equation}
The advective increment accounts for finite propagation,
whereas the diffusive increment controls the
multiplier of the annular error in
\eqref{eq:patchbound}.
The latter has width $c_{\rm diff}\sqrt D$ in units
of $h_X$, consistent with the diffusion scale discussed
in Section~\ref{sec:reg}.

We construct $\Omega_c$ from the auxiliary surface
cells covering the enlarged ball in \eqref{eq:radius},
with an outer cell layer for boundary discretization.
For elongated detected regions, unions of local
enlargements are employed.
Overlapping computational regions are merged while
preserving the classifications of their detected cells.
Using the available regularity classifications at both
time levels, we place the artificial boundary and its
reconstruction stencils in the retained RBF-FD regions.
Let $g^n$ and $g^{n+1}$ denote the boundary values
reconstructed from the retained RBF-FD approximation
at $t_n$ and the initial look-ahead solution
$U_*^{n+1}$, respectively.
The artificial boundary data in the local Eulerian
problem \eqref{eq:correction} are obtained by
linear interpolation,
\begin{equation}\label{eq:boundary}
g_h(\mathbf x,t)
=(1-\theta)g^n(\mathbf x)+\theta g^{n+1}(\mathbf x),
\qquad
\theta=(t-t_n)/\Delta t.
\end{equation}
This construction makes use of the regular RBF-FD
approximations at both time levels throughout the
local recomputation.
Although \eqref{eq:correction} is solved over
$\Omega_c$, only the solution in $\mathcal D$ is
retained, preserving the RBF-FD approximation in
the surrounding regular regions.

\subsection{Local DG and FV discretizations}\label{sec:solvers}
On each computational region $\Omega_c$ constructed
in Section~\ref{sec:patch}, we employ two local
Eulerian correction (LEC) schemes, denoted by
$\mathrm{LEC\!-\!DG}_1$ and $\mathrm{LEC\!-\!FV}_0$,
based on $P_1$-DG and $P_0$-FV, respectively.
The former is applied if $\mathcal D_D\neq\emptyset$
and the latter if $\mathcal D_F\neq\emptyset$.
When both classes are present, the two discretizations
are applied independently over the same computational
region with common initial and boundary data.
Their solutions are retained on the respective
detected regions.

Let $\mathcal T_c\subseteq\mathcal T_h$ be the
auxiliary mesh of $\Omega_{c,h}$, with
$\pi(\Omega_{c,h})=\Omega_c$.
Following \cite{dziuk,dedner,antonietti2015,giesselmann},
we approximate the mass and diffusion terms using
the flat cell measures and gradients.
The surface convection flux is transferred by the
Piola pullback
$\mathbf F_h=J_\pi(D\pi)^{-1}(\mathbf F\circ\pi)$,
where $(D\pi)^{-1}$ is understood between the
corresponding tangent spaces and $J_\pi$ is the
surface Jacobian.
In both discretizations, convection is treated
explicitly and diffusion implicitly.

For both discretizations, we employ the Rusanov flux
\begin{equation}\label{eq:rusanov}
\widehat f_e(v^-,v^+)
=\frac12\big(f_e(v^-)+f_e(v^+)\big)
+\frac{\alpha_e}{2}(v^--v^+),
\end{equation}
where $f_e(v)=\mathbf F_h(\cdot,v)\boldsymbol\cdot\bm\mu_e$,
with $\bm\mu_e$ denoting the conormal associated
with the chosen face orientation,
$\alpha_e\geq\sup_v|f_e'(v)|$ over the relevant
states and face points.
The numerical flux is shared by adjacent cells
with opposite signs.
The artificial boundary data \eqref{eq:boundary}
provide the exterior states, and the prescribed
physical boundary conditions are retained.

For the DG correction, let
$V_h=\{v_h\in L^2(\Omega_{c,h}):
v_h|_K\in\mathbb P_1(K),\ K\in\mathcal T_c\}$.
Using the surface DG framework of \cite{dedner}
and the numerical-flux formulation of \cite{cockburn},
we employ the convective form
\begin{align*}
c_h(w,v;g)
={}&-\sum_{K\in\mathcal T_c}
\int_K\mathbf F_h(w)\boldsymbol\cdot\nabla_Kv\,\dd S_h\\
&+\sum_{e\in\mathcal E_c^{\rm int}}
\int_e\widehat f_e(w^-,w^+)[v]\,\dd s_h
+\sum_{e\in\mathcal E_c^{\rm D}}
\int_e\widehat f_e(w,g)v\,\dd s_h.
\end{align*}
For diffusion, we employ the symmetric interior
penalty (SIP) form \cite{arnold2002,antonietti2015}
% \begin{align*}
% a_h(w,v)
% =\sum_{K\in\mathcal T_c}
% \int_K\nabla_Kw\boldsymbol\cdot\nabla_Kv\,\dd S_h-\sum_{e\in\mathcal E_c}
% \int_e\left(
% \{\partial_\mu w\}[v]
% +\{\partial_\mu v\}[w]
% -\frac{\sigma_e}{h_e}[w][v]
% \right)\dd s_h,
% \end{align*}
\begin{align*}
a_h(w,v)
=\sum_{K\in\mathcal T_c}\!
\int_K\nabla_Kw\boldsymbol\cdot\nabla_Kv\,\dd S_h
-\sum_{e\in\mathcal E_c}\!
\int_e\left(
\{\partial_\mu w\}[v]
+\{\partial_\mu v\}[w]
-\frac{\sigma_e}{h_e}[w][v]
\right)\dd s_h,
\end{align*}
where $\mathcal E_c=\mathcal E_c^{\rm int}
\cup\mathcal E_c^{\rm D}$ consists of the interior
and prescribed-data faces.
On interior faces, $[v]=v^--v^+$ and
$\{\partial_\mu v\}
=(\partial_{\mu^-}v^--\partial_{\mu^+}v^+)/2$,
with one-sided traces on boundary faces.
The penalty $\sigma_e$ is sufficiently large and
$h_e$ denotes the local element size.
The associated boundary functional is
$\ell_g(v)=
\sum_{e\in\mathcal E_c^{\rm D}}
\int_e g\left(
\frac{\sigma_e}{h_e}v-\partial_\mu v
\right)\dd s_h$.
Starting from the cellwise $L^2$ projection of
$u_h^n\circ\pi$ onto $V_h$, we advance the convective
part by the second-order SSP RK method
\cite{cockburn},
\begin{align*}
(w_h^{(1)},v_h)
&=(w_h^n,v_h)
-\Delta t\,c_h(w_h^n,v_h;g^n),\\
(w_h^*,v_h)
&=\frac12(w_h^n+w_h^{(1)},v_h)
-\frac{\Delta t}{2}
c_h(w_h^{(1)},v_h;g^{n+1}).
\end{align*}
We employ the cell-average-preserving vertex-based
slope limiter of \cite{kuzmin2010}, with the boundary
treatment of \cite{kuzmin2014}.
Limiting is performed at the beginning of each
convective step and after each RK stage,
and the limited polynomials are used in the
subsequent updates.
The diffusive part is subsequently advanced by
backward Euler, yielding
\begin{equation}\label{eq:dgupdate}
\begin{aligned}
(w_h^{n+1},v_h)
+\varepsilon\Delta t\,a_h(w_h^{n+1},v_h)
=(w_h^*,v_h)
+\varepsilon\Delta t\,\ell_{g^{n+1}}(v_h)
\end{aligned}
\end{equation}
for all $v_h\in V_h$, where $(\cdot,\cdot)$ denotes
the $L^2$ inner product on $\Omega_{c,h}$.

For the FV correction, following the flat-element
formulation of \cite{giesselmann}, we approximate
the solution by the cell averages $V_K^n$,
initialized by
$V_K^n=|K|^{-1}\int_Ku_h^n\circ\pi\,\dd S_h$.
Combine the Rusanov flux \eqref{eq:rusanov}
with the standard two-point diffusion flux
\cite{eymard},
\begin{equation}\label{eq:fvupdate}
\begin{aligned}
|K|\frac{V_K^{n+1}-V_K^n}{\Delta t}
&+\sum_{e\subset\partial K}
\mathcal F_{K,e}(V_K^n,V_{K_e}^n)+\varepsilon\sum_{e\subset\partial K}
T_e(V_K^{n+1}-V_{K_e}^{n+1})=0,
\end{aligned}
\end{equation}
where $\mathcal F_{K,e}$ is the outward-oriented
integral of \eqref{eq:rusanov} over $e$.
The diffusion transmissibility on admissible
orthogonal control volumes is
$T_e=|e|/d_{K,K_e}$, with $d_{K,K_e}$ measured
between the cell centers after unfolding the
adjacent flat cells.
At Dirichlet faces, the prescribed boundary data
provide the exterior states at $t_n$ for convection
and at $t_{n+1}$ for diffusion, with the corresponding
boundary transmissibilities.

For $\varepsilon=0$, the boundary data enter only
through entropy-admissible convective numerical
fluxes. The local approximations obtained from
\eqref{eq:dgupdate} and \eqref{eq:fvupdate}
are advanced to $t_{n+1}$ and combined with the
retained RBF-FD approximation as described below.

\subsection{Local time stepping and selective acceptance}\label{sec:algorithm}
Unlike the characteristic predictor
\eqref{eq:predictor}, the local time step is chosen according to the
advective CFL restrictions of the RKDG and FV
discretizations \cite{cockburn,giesselmann}.
To retain the time-stepping advantage of the
characteristic approximation, we subdivide $[t_n,t_{n+1}]$ only within the local
Eulerian computational regions $\Omega_c$.
Taking $\delta t_{\max}$ as the minimum of the
admissible time steps of the active discretizations
on $\Omega_c$, we set
\begin{equation}\label{eq:substeps}
M_c=\max\left\{1,
\left\lceil\frac{\Delta t}{\delta t_{\max}}\right\rceil
\right\},
\qquad
\delta t=\frac{\Delta t}{M_c}.
\end{equation}
The DG and FV updates are accordingly applied
at $\tau_j=t_n+j\delta t$, $j=0,\ldots,M_c$,
with the boundary data \eqref{eq:boundary}
evaluated at the corresponding time levels.

Let $w_{h,D}^{n+1}$ and $w_{h,F}^{n+1}$ denote the
lifted DG and FV solutions at $t_{n+1}$, respectively.
Following the regularity partition, we accept
\begin{equation}\label{eq:accept}
u_h^{n+1}(\mathbf x)=
\begin{cases}
w_{h,D}^{n+1}(\mathbf x),
&\mathbf x\in\mathcal D_D,\\
w_{h,F}^{n+1}(\mathbf x),
&\mathbf x\in\mathcal D_F,\\
u_R^{n+1}(\mathbf x),
&\mathbf x\in\mathcal M\setminus\mathcal D,
\end{cases}
\end{equation}
componentwise over the detected regions.
On cell interfaces, the accepted values are evaluated
using a fixed trace convention, with priority given
to the lower regularity class.
The accepted nodal values and local representations
are retained for the subsequent time step.

The CPEC method, summarized in Algorithm~\ref{alg:master},
combines $\mathrm{OSC\!-\!FD}_m$ with dual-time kernel
adaptation and the two local Eulerian correction schemes
$\mathrm{LEC\!-\!DG}_1$ and $\mathrm{LEC\!-\!FV}_0$.
The regularity partition is updated at every time step,
allowing previously corrected regions to return to
the characteristic approximation.

\begin{algorithm}[t]
\caption{One time step of the CPEC method.}
\label{alg:master}
\begin{algorithmic}[1]
\Require Accepted solution $u_h^n$.
\Ensure Accepted solution $u_h^{n+1}$.

\State Compute the departure points $\mathbf y_i^n$
and transported data $F^n$, and obtain $U_*^{n+1}$
by the $\mathrm{OSC\!-\!FD}_{m_{\rm ref}}$
predictor \eqref{eq:predictor}.

\State Apply the regularity estimator
\eqref{eq:intrinsic-regularity} to $U_*^{n+1}$
and construct the partition \eqref{eq:partition}.

\State Identify the nodes requiring kernel adaptation
by \eqref{eq:regularity-change}, and construct the
Eulerian patches from $X_D\cup X_F$ using
the patch-radius rule \eqref{eq:radius}.

\State Perform the following local corrections
independently:
\Statex \quad (a) Select the kernel orders by
\eqref{eq:target} and recompute the local
$\mathrm{OSC\!-\!FD}_m$ approximation
by \eqref{eq:adapted}.
\Statex \quad (b) On each $\Omega_c$, starting from
$u_h^n|_{\Omega_c}$, apply
$\mathrm{LEC\!-\!DG}_1$ \eqref{eq:dgupdate}
if $\mathcal D_D\neq\emptyset$ and
$\mathrm{LEC\!-\!FV}_0$ \eqref{eq:fvupdate}
if $\mathcal D_F\neq\emptyset$, independently,
using \eqref{eq:boundary} and \eqref{eq:substeps}.

\State Form $u_h^{n+1}$ by the selective acceptance
rule \eqref{eq:accept}.
\end{algorithmic}
\end{algorithm}

\section{Numerical experiments}\label{sec:experiments}
We examine the CPEC method for conservation laws
with different fluxes and viscosity coefficients
on closed and open manifolds.
We first investigate the transport of existing
discontinuities and the formation and propagation
of shocks from smooth initial data on closed curves.
We then examine the regularity-guided adaptation
near the physical boundary of an open surface.
Finally, we consider a nonconvex conservation law
on a Dupin cyclide, focusing on vanishing-viscosity
behavior, mass conservation, and computational
locality.

\subsection{Example 1. Vanishing viscosity and shock formation on closed curves}
\label{sec:exp_curves}
To examine the role of regularity-guided correction,
we compare CPEC with $\mathrm{OSC\!-\!FD}_5$ and
a global $P_0$-FV discretization.
Both characteristic approximations use the
first-order backtracking and backward Euler
diffusion step described in Section~\ref{sec:global},
with $m_{\rm ref}=5$ for the initial CPEC prediction.

We first consider linear advection--diffusion
on the unit circle
$\M=\{\mathbf x=(x_1,x_2)^T\in\mathbb R^2:
x_1^2+x_2^2=1\}$,
with the flux $\mathbf F(\mathbf x,u)=u\bm\tau(\mathbf x)$,
where $\bm\tau(\mathbf x)=(-x_2,x_1)^T$ denotes
the counterclockwise unit tangent.
Unlike the modified profile considered in
\cite{trajectory}, we retain the discontinuities
in the original Jiang--Shu profile
\cite[Section~8.1, Example~1]{jiang1996efficient}
and set the initial condition
$u_0(\mathbf x)
=u_{\mathrm{JS}}(\theta(\mathbf x)/\pi-1)$,
where $u_{\mathrm{JS}}$ is the original profile
on $[-1,1]$ and $\theta(\mathbf x)\in[0,2\pi)$
is the polar angle.
The inviscid solution returns to its initial
profile after each revolution.

We take $N=20\,000$ uniformly spaced nodes with
arclength spacing $h=2\pi/N$ and use $20$-point
stencils for both characteristic approximations.
The main time step is set to $\Delta t=2\pi/600$,
with a target CFL number of $0.3$ for the local
Eulerian corrections and the global FV discretization.
To examine the vanishing-viscosity behavior over
multiple revolutions in relation to
Proposition~\ref{prop:one}, we take
$\varepsilon=10^{-k}$ for $k=2,2.5,\ldots,14$
and compare the numerical solutions with the
corresponding inviscid solution at $T=2\pi$
and $T=20\pi$.

\begin{figure}[t]
\centering
\includegraphics[width=\linewidth]
{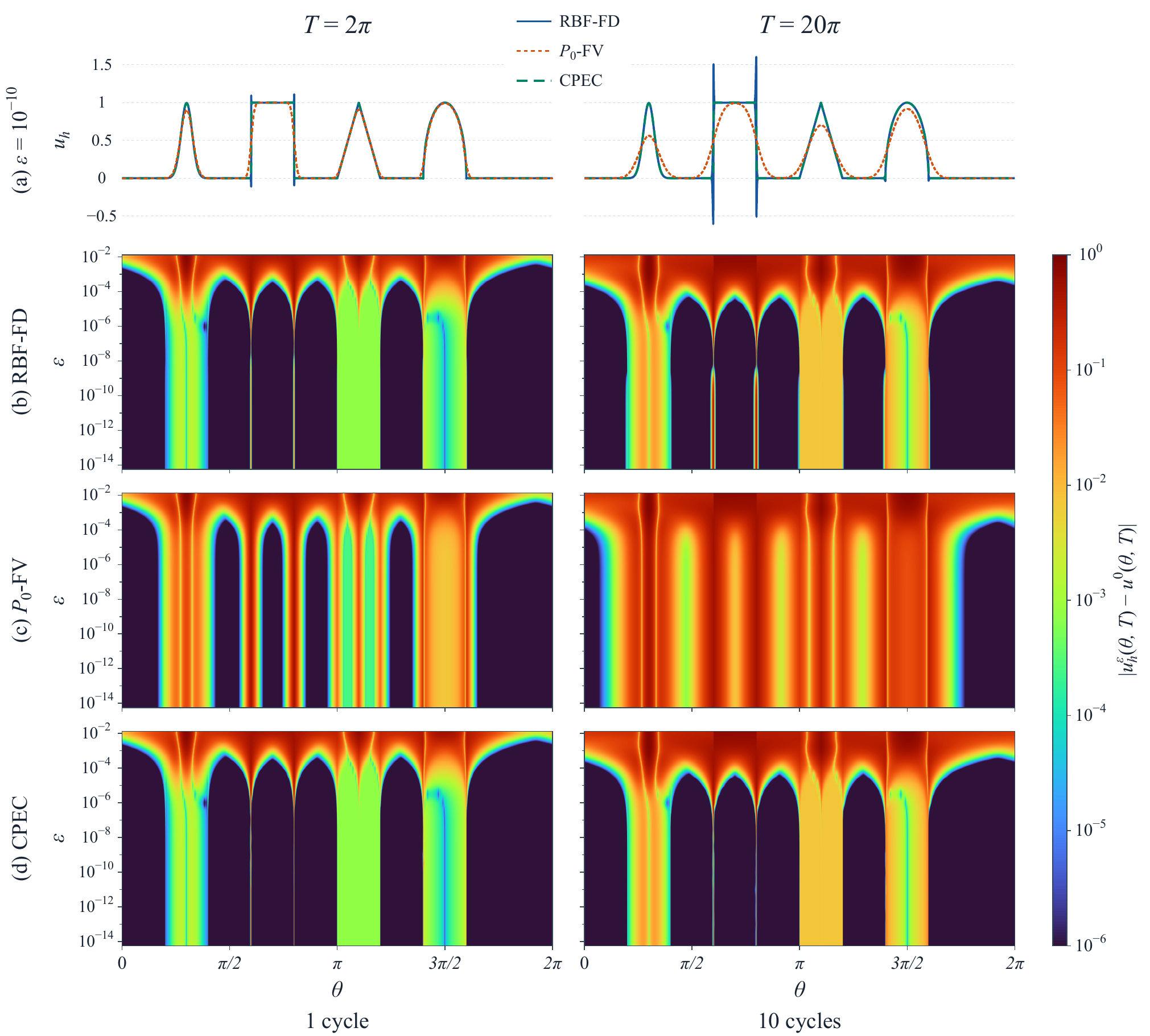}
\par\setlength{\abovecaptionskip}{4pt}
\caption{(Example 1) Transport of discontinuous
data in the vanishing-viscosity regime.
(a) Numerical solutions at $\varepsilon=10^{-10}$.
(b)--(d) Difference functions
$|u_h^\varepsilon(\theta,T)-u^0(\theta,T)|$
for fixed-order RBF-FD, global $P_0$-FV, and CPEC,
respectively, displayed on a common logarithmic
color scale.
The left and right columns correspond to
$T=2\pi$ (1 cycle) and $T=20\pi$ (10 cycles), respectively.}
\label{fig:shu_heatmap}
\vspace{-1mm}
\end{figure}

At $\varepsilon=10^{-10}$, the numerical solutions
in Fig.~\ref{fig:shu_heatmap}(a) illustrate the
distinct behavior of the three discretizations.
While $\mathrm{OSC\!-\!FD}_5$ retains sharp
transitions, the oscillations near the jumps grow
substantially over successive revolutions.
In contrast, the global $P_0$-FV approximation
exhibits considerable numerical dissipation.
By confining the Eulerian recomputation to local
subdomains, CPEC maintains sharper transitions
than the global FV approximation, with overshoots
and undershoots below $5\times10^{-4}$ at both
output times.

% To relate these observations to the spatial resolution
% discussed in Section~\ref{sec:reg}, we measure the
% transition width $\ell$ between the $0.1$ and $0.9$
% crossings at the rising edge of the square pulse.
% At $T=2\pi$ and $\varepsilon=10^{-10}$, the viscous
% reference has a transition width of approximately
% $0.58h_X$, indicating a layer narrower than the
% sampling scale.
% The corresponding widths for CPEC and the global
% $P_0$-FV approximation are approximately $29h_X$
% and $608h_X$, respectively.
% Thus, the local Eulerian correction suppresses
% oscillations in the under-resolved layer without
% introducing the excessive numerical dissipation
% observed in the global FV approximation.

Fig.~\ref{fig:shu_heatmap}(b)--(d) further examine
the vanishing-viscosity behavior through the
difference functions
$|u_h^\varepsilon(\theta,T)-u^0(\theta,T)|$.
As viscosity decreases, the differences eventually
become dominated by the numerical approximation
rather than physical diffusion.
CPEC exhibits considerably smaller differences
than the global $P_0$-FV approximation over most
of the domain, while closely following the fixed-order
RBF-FD approximation away from the corrected regions.
Near the jumps, however, the difference bands for
RBF-FD initially contract as viscosity decreases
and subsequently broaden, particularly at
$T=20\pi$ for $\varepsilon$ below approximately
$10^{-8}$.
This observation is consistent with
Proposition~\ref{prop:one}, as the diminishing
contribution of discrete diffusion limits its
ability to attenuate interpolation-induced
oscillations.
The corresponding differences for CPEC remain
more localized near the jumps, illustrating the
effect of regularity-guided correction over
successive revolutions.
The narrow bands of small differences within
individual pulses arise where the numerical
and inviscid profiles nearly intersect.

Having examined the transport of existing discontinuities,
we now investigate shock formation and propagation from
smooth initial data by considering the viscous Burgers
equation on the ellipse
$\M=\{\mathbf x\in\mathbb R^2:x_1^2/4+x_2^2=1\}$.
We take flux $\mathbf F(\mathbf x,u)=\frac12u^2\bm\tau(\mathbf x)$
and initial condition $u_0(\mathbf x)=1+0.3x_2$, where
$\bm\tau(\mathbf x)=(-4x_2,x_1)^T/(16x_2^2+x_1^2)^{1/2}$
is the counterclockwise unit tangent.
Let $s$ denote the arclength from $(2,0)$ and $L$ the
perimeter of $\M$.
Since $\min_{s}\partial_s u_0=-0.3$, the corresponding
inviscid solution first develops a shock at $t_s=10/3$.

Choose $\varepsilon=10^{-8}$, $N=4000$ uniformly spaced
nodes with arclength spacing $h=L/N$, and
$\Delta t=10^{-3}$ up to $T=6$.
Both characteristic approximations employ the same
time discretization as in the preceding test, while
the Eulerian discretizations use two substeps per
main time step.
The reference solution $u_{\rm ref}$ is obtained
by the Hopf--Cole transformation at the same
viscosity.
By symmetry in a frame moving at unit speed,
the reference front follows
$s_{\rm ref}(t)=(L/2+t)\bmod L$.
We compute the discrete $L^2$ error outside a
neighborhood of the reference front,
\begin{align*}
E_h(t)=\left(
h\sum_{d_L(s_i,s_{\rm ref}(t))>10h}
|u_h(s_i,t)-u_{\rm ref}(s_i,t)|^2
\right)^{1/2},
\end{align*}
where $d_L$ denotes the periodic arclength distance.

\begin{figure}[t]
\centering
\includegraphics[width=0.8\linewidth]
{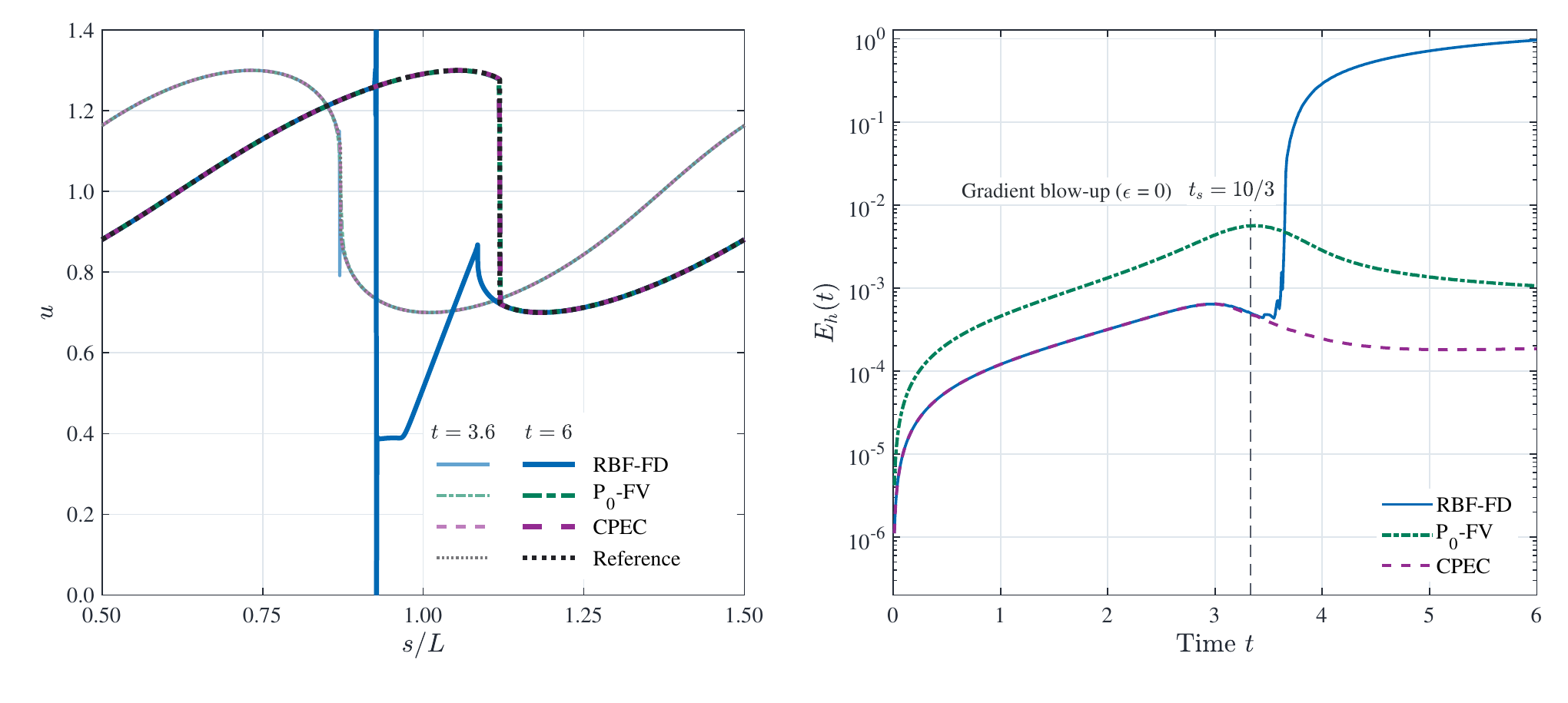}
\par\setlength{\abovecaptionskip}{4pt}
\vspace{-1mm}
\caption{(Example 1) Shock formation and
propagation on the ellipse.
Left: numerical and reference solutions at
$t=3.6$ (thin lines) and $t=6$ (thick lines),
plotted in the normalized arclength coordinate
$s/L$ with periodic extension.
Right: discrete $L^2$ errors $E_h(t)$ outside the
reference-front neighborhood of width $20h$.
The vertical dashed line indicates the inviscid
shock formation time $t_s=10/3$.}
\label{fig:burgers_solution}
\vspace{-0.5mm}
\end{figure}

As shown in Fig.~\ref{fig:burgers_solution},
CPEC and $\mathrm{OSC\!-\!FD}_5$ exhibit nearly
identical accuracy before the formation of the
steep front.
Beyond $t_s$, however, the front predicted by
$\mathrm{OSC\!-\!FD}_5$ progressively lags behind
the reference front, whereas both CPEC and the
global FV approximation capture its propagation
accurately.
This illustrates the importance of locally
recomputing the original conservation law after
shock formation.
By retaining the characteristic approximation
outside the detected regions, CPEC also yields
smaller errors than the global FV approximation.
The sharp increase in $E_h(t)$ for
$\mathrm{OSC\!-\!FD}_5$ reflects, in particular,
the displacement of its numerical front outside
the excluded neighborhood.

\subsection{Example 2. Compression of a smooth pulse on an ellipsoidal cap}
\label{sec:exp_cap}
We next examine the ability of CPEC to resolve
increasingly narrow solution structures near the
physical boundary of an open surface.
We take $\M$ to be the upper half of the ellipsoid
$(x/2)^2+(y/1.4)^2+(z/1.6)^2=1$ with $z\geq0$
and impose the homogeneous Dirichlet condition
on $\partial\M$.
The flux is given by
$\mathbf F(\mathbf x,u)=u\mathbf b(\mathbf x)$, where
\[
\mathbf b(\mathbf x)=
\nabla_{\M}\Psi(\mathbf x)\times\widehat{\mathbf N}(\mathbf x),
\qquad
\Psi(\mathbf x)=\frac{2yz}{\sqrt{y^2+z^2+0.2^2}}.
\]
Here $\widehat{\mathbf N}$ is the outward unit normal.
The stream function $\Psi$ generates a divergence-free
tangential velocity field satisfying
$\mathbf b\cdot\bm\mu=0$ on $\partial\M$,
where $\bm\mu$ is the outward unit conormal.

We consider a smooth pulse centered at
$\mathbf c=(c_x,0,c_z)^T
\approx(1.937086,0,0.398153)^T$, with the initial condition
\[
u_0(\mathbf x)=r^2\exp\left(
1-r^2-\frac{(x-c_x)^2+(z-c_z)^2}{0.30^2}
-\frac{y^2}{0.70^2}\right),
\qquad r=\frac{z}{c_z}.
\]
Both $u_0$ and its surface gradient vanish on
$\partial\M$.
Along the invariant meridian $y=0$, the characteristic
speed $2z/\sqrt{z^2+0.2^2}$ decreases towards the
equator, resulting in longitudinal compression
of the pulse.
We use a triangulation with $150\,109$ vertices
and $298\,887$ triangles, and take
$\varepsilon=10^{-8}$ and $\Delta t=0.01$ up to $T=0.5$.
The characteristic trajectories are approximated
as in the preceding examples.
\begin{figure}[t]
\centering
\includegraphics[width=0.9\linewidth]
{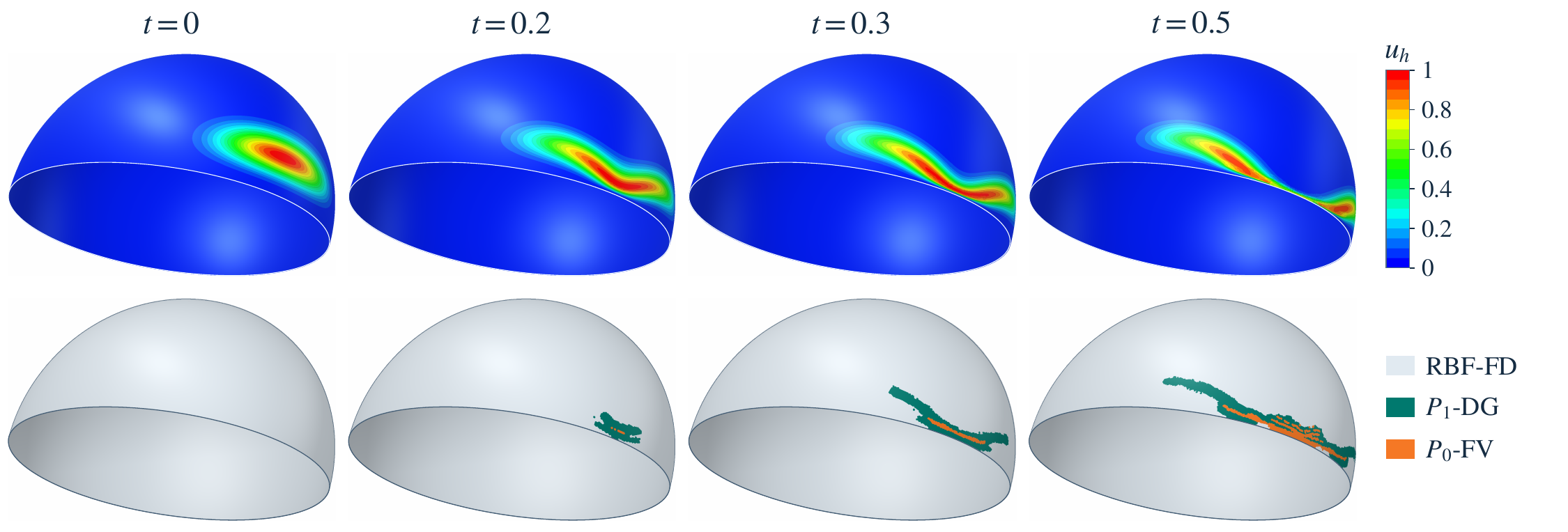}
\vspace{-1mm}
\caption{(Example 2) Pulse compression and evolution
of regularity-guided correction regions.
Top: numerical solutions at $t=0,0.2,0.3,0.5$
on a common color scale clipped to $[0,1]$.
Bottom: the corresponding correction regions
$\mathcal D_D$ and $\mathcal D_F$ associated with
$\mathrm{LEC\!-\!DG}_1$ and $\mathrm{LEC\!-\!FV}_0$,
respectively, with $\mathrm{OSC\!-\!FD}_m$
retained on $\M\setminus\mathcal D$.}
\label{fig:cap_dirichlet}
\vspace{-1mm}
\end{figure}

Fig.~\ref{fig:cap_dirichlet} illustrates the
compression of the initially smooth pulse towards
the equator.
As the pulse becomes increasingly under-resolved,
the regularity partition \eqref{eq:partition}
identifies regions requiring DG and FV corrections,
with the latter concentrated near the steepest
transitions.
The characteristic approximation is retained
elsewhere.
This illustrates how the spatial resolution
analysis in Section~\ref{sec:reg} guides the
selection of local discretizations as the
solution evolves.

\subsection{Example 3. A nonconvex flux on a Dupin cyclide}
\label{sec:exp_cyclide}
We consider the Buckley--Leverett problem on the Dupin
cyclide with the piecewise constant initial data of
Chu et al.~\cite[Example~3]{chu2026apcpweno}.
The inviscid CPEC solution and its comparison with
AP-cp-WENO are also reported in \cite{regularity}.
Here we examine how viscosity affects the solution
and the extent of Eulerian recomputation.
The flux is given by
\[
\mathbf F(\mathbf x,u)=f_{\mathrm{BL}}(u)\mathbf B(\mathbf x),
\quad
f_{\mathrm{BL}}(u)=\frac{4u^2}{4u^2+(1-u)^2}, \quad \mathbf B(\mathbf x)=\widehat{\mathbf N}(\mathbf x)
\times(1,-1,0)^T.
\]
This example illustrates a limitation of characteristic
prediction for discontinuous data.
With nodal initial values in $\{0,1\}$, the identities
$f_{\mathrm{BL}}'(0)=f_{\mathrm{BL}}'(1)=0$ give
$\mathbf y_i^0=\mathbf x_i$.
For $\varepsilon=0$, exact nodal interpolation in the
predictor \eqref{eq:predictor} then reproduces the
initial values.
Repeated prediction alone would leave them unchanged.
Yet the jump in normal flux across an initial interface
with unit conormal $\bm\mu$ is, up to sign,
$\mathbf B\cdot\bm\mu$, since
$f_{\mathrm{BL}}(1)-f_{\mathrm{BL}}(0)=1$.
Where this quantity is nonzero, a stationary jump
violates the Rankine--Hugoniot condition.
The predicted jump can thus trigger local Eulerian
recomputation.

\begin{figure}[t]
\centering
\includegraphics[width=0.9\linewidth]
{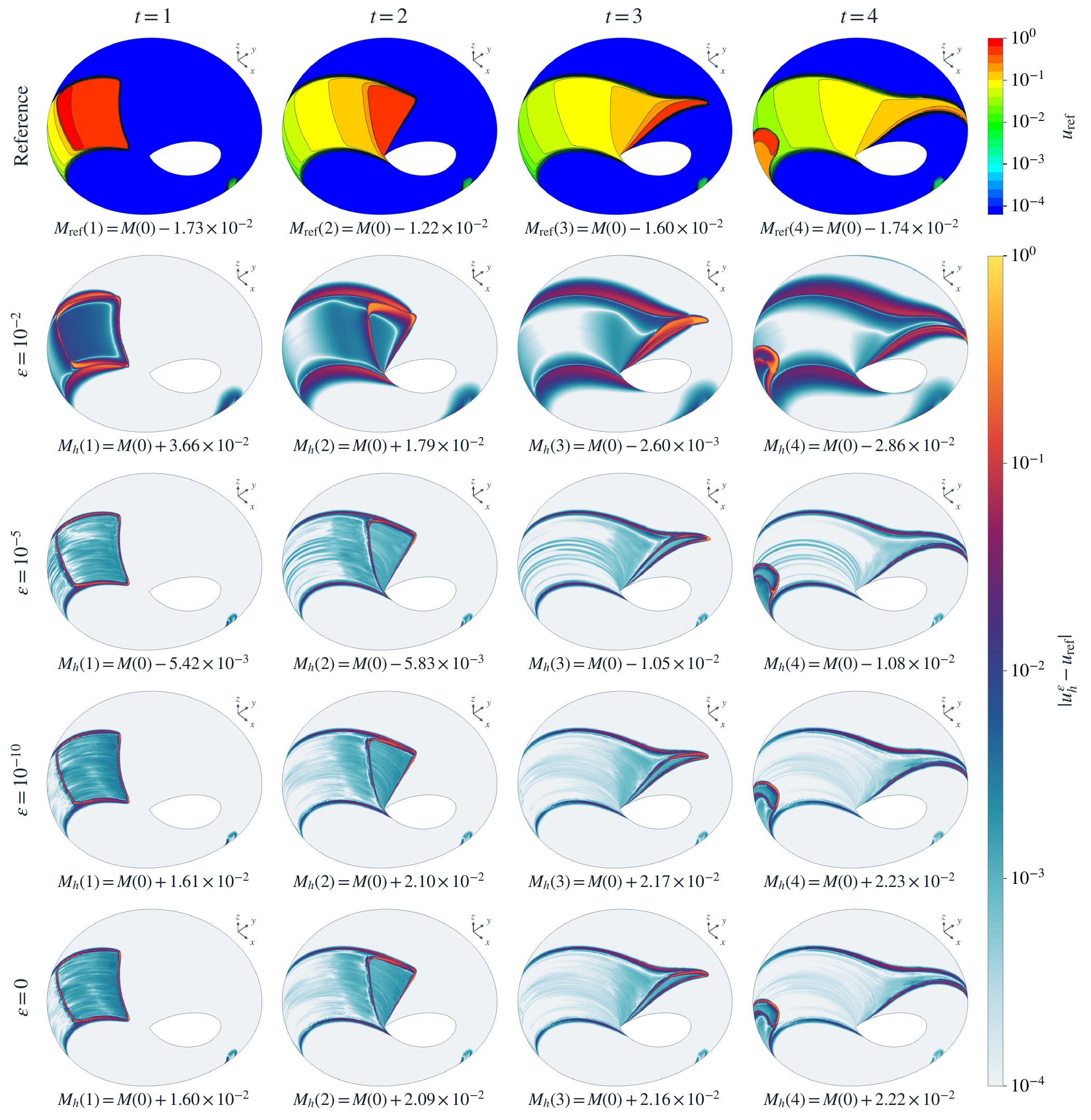}
\vspace{-1mm}
\caption{(Example 3) Vanishing-viscosity behavior
and mass conservation on the Dupin cyclide.
The top row shows the inviscid AP-cp-WENO reference
solution $u_{\rm ref}$.
The subsequent rows show the absolute difference
functions $|u_h^\varepsilon-u_{\rm ref}|$ for
$\varepsilon=10^{-2},10^{-5},10^{-10}$, and $0$,
respectively, on a common logarithmic color scale.
The columns correspond to $t=1,2,3,4$.
The annotations below each panel indicate the
signed deviation of the discrete mass from the
initial mass $M(0)\approx5.042415$.}
\label{fig:cyclide_solution}
\vspace{-1mm}
\end{figure}

We use a surface triangulation with $529\,464$ vertices
and $1\,058\,928$ triangles, and take $\Delta t=1/130$
up to $T=4$. For the comparison in Fig.~\ref{fig:cyclide_solution},
we use $\varepsilon=10^{-2},10^{-5},10^{-10}$, and $0$.
The characteristic trajectories are approximated as
in the preceding examples.
For all four viscosities, we use a common inviscid
numerical reference $u_{\rm ref}$ computed by
AP-cp-WENO \cite{chu2026apcpweno} with fifth-order
WENO finite differences and third-order Runge--Kutta
time integration on a Cartesian narrow band.
CPEC uses the closest-point map to project the
backtracked points onto $\M$ and advances the
predictor at surface nodes.
We evaluate the difference functions
$|u_h^\varepsilon(\mathbf x,t)-u_{\rm ref}(\mathbf x,t)|$
at common surface locations.

Since $\M$ is closed, the continuous problem
conserves the mass $M(t)=\int_{\M}u\,\dd S$
for all $\varepsilon\geq0$.
We approximate the mass of the accepted solution
\eqref{eq:accept} by
\begin{equation}\label{eq:mass}
M_h(t)=\sum_{K\in\mathcal T_h}
\int_K u_h(\pi(\mathbf x),t)\,\dd S_h,
\end{equation}
using numerical quadrature on the auxiliary
triangulation.
The corresponding mass of the reference solution
is denoted by $M_{\rm ref}(t)$.

As shown in Fig.~\ref{fig:cyclide_solution},
the differences from the inviscid reference
extend over relatively broad regions surrounding
the fronts for $\varepsilon=10^{-2}$.
As viscosity decreases, the largest differences
become increasingly localized near the moving
fronts.
In particular, the difference fields for
$\varepsilon=10^{-10}$ and $0$ are nearly
indistinguishable on the scale of the figure,
consistent with the expected vanishing-viscosity
behavior.
The mass deviations reported in
Fig.~\ref{fig:cyclide_solution} remain small for
both CPEC and the AP-cp-WENO reference solution.
For CPEC, the deviations from the initial mass
$M(0)$ remain below $0.73\%$ at the displayed times
for all four viscosities, despite the absence of
an explicit global conservation constraint across
representation changes.

\begin{figure}[t]
\centering
\includegraphics[width=0.9\linewidth]
{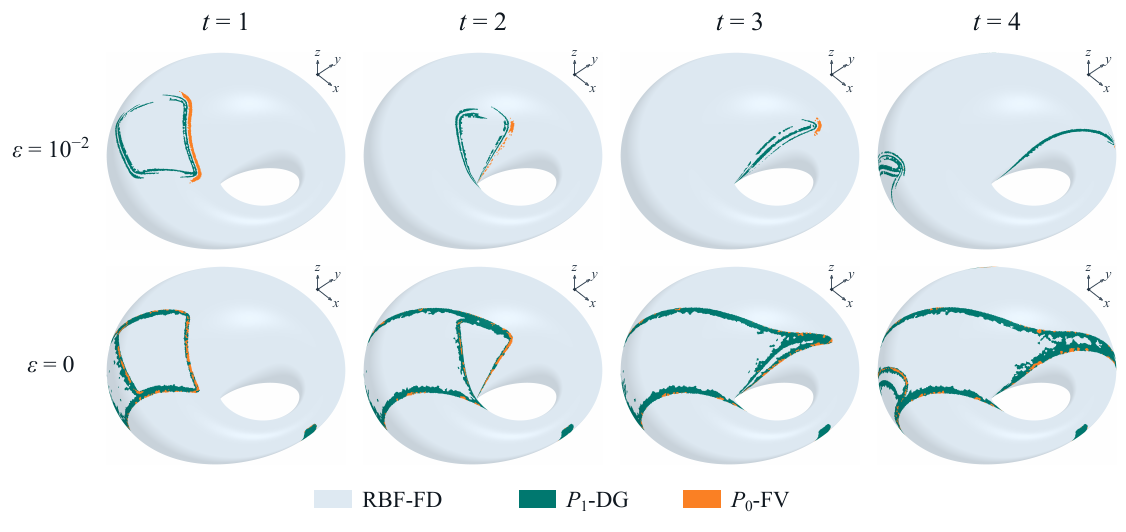}
\vspace{-2mm}
\caption{(Example 3) Evolution of regularity-guided
correction regions on the Dupin cyclide.
The correction regions $\mathcal D_D$ and
$\mathcal D_F$ correspond to
$\mathrm{LEC\!-\!DG}_1$ and $\mathrm{LEC\!-\!FV}_0$,
respectively, with $\mathrm{OSC\!-\!FD}_m$
retained on $\M\setminus\mathcal D$.
The columns correspond to $t=1,2,3,4$ for
$\varepsilon=10^{-2}$ (top) and $0$ (bottom).}
\label{fig:cyclide_partition}
\vspace{-1mm}
\end{figure}

Fig.~\ref{fig:cyclide_partition} illustrates
the evolution of the regularity-guided correction
regions along the moving fronts.
The inviscid computation requires a larger correction
region, with FV corrections concentrated near
the steep fronts and DG corrections extending
into the neighboring transition regions.
At $T=4$, the detected regions occupy approximately
$1.6\%$ and $13.8\%$ of the surface for
$\varepsilon=10^{-2}$ and $0$, respectively.
Including the buffers prescribed by
\eqref{eq:radius}, the corresponding computational
regions occupy approximately $5.6\%$ and $20.3\%$
of the surface.

\section{Conclusion}\label{sec:conclusions}
We have developed a regularity-guided CPEC method
for surface viscous conservation laws.
The discrete vanishing-viscosity and thin-layer
consistency analyses motivate the selection of
local discretizations according to the regularity
supported by scattered data rather than the
analytical smoothness of the solution alone.
The characteristic prediction guides the selection
of Eulerian corrections, while the dual-time
regularity comparison identifies where the local
kernel approximation should be adapted.
The localization estimate provides a mathematical
basis for constructing the correction subdomains,
on which the original conservation law is
recomputed using the local Eulerian correction
schemes $\mathrm{LEC\!-\!DG}_1$ and
$\mathrm{LEC\!-\!FV}_0$.
Numerical experiments illustrate that selective
acceptance resolves evolving low-regularity
structures while retaining the characteristic
approximation over most of the surface.
Global conservation across representation changes
and convergence of the complete hybrid scheme
remain open issues.
A further direction is the development of
conservative meshfree Eulerian corrections to
reduce the reliance on auxiliary surface
triangulations.

\bibliographystyle{siamplain}
\bibliography{references}
\end{document}